\documentclass[11pt,a4paper,reqno]{amsart}
\usepackage[margin=28mm]{geometry}
\usepackage{amsmath,amssymb,amsthm}
\usepackage[expansion=false]{microtype}
\makeatletter
\providecommand*{\MT@suspend@tagging}{}
\makeatother
\usepackage[hidelinks,bookmarksnumbered]{hyperref}
\hypersetup{pdftitle={Linear-size equal-weight sampling up to the quadratic moment}}
\newtheorem{theorem}{Theorem}[section]
\newtheorem{lemma}[theorem]{Lemma}
\newtheorem{corollary}[theorem]{Corollary}
\newtheorem{remark}[theorem]{Remark}
\numberwithin{equation}{section}
\DeclareMathOperator{\supp}{supp}
\DeclareMathOperator{\sgn}{sgn}
\newcommand{\R}{\mathbb R}

\newcommand{\Z}{\mathbb Z}

\newcommand{\1}{\mathbf 1}

\newcommand{\var}{\operatorname{Var}}

\newcommand{\Fr}{\mathrm F}

\newcommand{\ip}[2]{\langle #1,#2\rangle}
\newcommand{\norm}[1]{\lVert #1\rVert}

\allowdisplaybreaks[2]
\def\SS{\mathbb{S}}

\renewcommand{\SS}{\mathbb S}

\newcommand{\f}{\frac}
\newcommand{\Bl}{\Bigl}
\newcommand{\Br}{\Bigr}

\def\cG{{\mathcal G}}

\def\cU{{\mathcal U}}

\def\cW{{\mathcal W}}

 \def \<{\langle}
\def\>{\rangle}

\def \Og{\Omega}

\def\al{\alpha}

\def\la{\lambda}

\def\RR{\mathbb{R}}
\def\da{\delta}
\def\sa{\sigma}
\def\SS{\mathbb{S}}
\def\EE{\mathbb{E}}

\def\vi{\varphi}

\def\T{\mathsf T}

 \def \supp{\operatorname{supp}}
\def \sp{\operatorname{span}}

\def\f{\frac}

\def\Bl{\Bigl}
\def\Br{\Bigr}

\newcommand{\be}{\begin{equation}}
\newcommand{\ee}{\end{equation}}

\def\og{\omega}
\def\la{\langle}
\def\ra{\rangle}
\def\be{\beta}
\def\NN{\mathbb{N}}

\newcommand{\eq}[1]{\begin{align*}#1\end{align*}}

\newcommand{\beq}{\begin{equation}}
\newcommand{\enq}{\end{equation}}

\newcommand{\E}{\mathbb E}
\newcommand{\Prob}{\mathbb P}

\newcommand{\op}{\operatorname{op}}

\allowdisplaybreaks[1]
\title[Equal-weight sampling discretization of $L_p$ norms]{Linear-size simultaneous equal-weight sampling discretization in $L_p$ for $0<p\leq 2$}
\author{Feng Dai}
\address{F.~Dai, Department of Mathematical and Statistical Sciences, University of Alberta, Edmonton, Alberta T6G 2G1, Canada}
\email{fdai@ualberta.ca}

\author{Egor Kosov}
\address{E.~Kosov, Centre de Recerca Matem\`atica, Campus de Bellaterra, Edifici~C 08193
Bellaterra (Barcelona), Spain.}
\email{kosoved09@gmail.com}

\begin{document}

\begin{abstract}
Let \(F\subset L_\infty(\mu)\) be an \(N\)-dimensional subspace on a
probability space \((\Omega,\mu)\) satisfying the \((2,\infty)\)-Nikolskii
inequality \(\|f\|_\infty\le\sqrt{KN}\,\|f\|_2\).
For any \(p_0\in(0,1]\) and \(0<\varepsilon<1\), we show that there exist
sampling points \(\xi^1,\ldots,\xi^m\in\Omega\) (repetitions allowed)
such that
\[
 (1-\varepsilon)\int_\Omega |f|^p\,d\mu
 \le \frac{1}{m}\sum_{j=1}^m |f(\xi^j)|^p
 \le (1+\varepsilon)\int_\Omega |f|^p\,d\mu
\]
simultaneously for all \(f\in F\) and \(p\in[p_0,2]\), with
\(m\le C_{p_0}KN\varepsilon^{-2/p_0}[\log(2/\varepsilon)]^{1/p_0}\)
for \(0<p_0<1\) and
\(m\le CKN\varepsilon^{-2}[\log(2/\varepsilon)]^3\)
for \(p_0=1\).
This achieves the sharp linear order \(KN\) with no logarithmic overhead
in \(N\).
Via Lewis's change-of-density method, this also yields linear-size
\((1+\varepsilon)\)-embeddings of \(N\)-dimensional subspaces of
\(L_p(\mu)\) into \(\ell_p^m\) for every \(0<p<2\).
The key ingredient is a new paired selection theorem for tight frames,
of independent interest, extending the celebrated
Marcus--Spielman--Srivastava (MSS) theorem from \(p=2\) simultaneously
to all \(p\in[p_0,2]\).
\end{abstract}

\maketitle

\section{Introduction and main results}\label{sec:intro}

Let $(\Omega, \mu)$ be a probability space. For $0 < p \le \infty$, let $L_p(\mu) \equiv L_p(\Omega,\mu)$ denote the usual Lebesgue space of measurable functions $f\colon\Omega \to \mathbb{C}$ with finite quasi-norm
\[
\|f\|_{L_p(\mu)} = \left( \int_{\Omega} |f|^p\, d\mu \right)^{1/p},
\]
with the usual modification for $p=\infty$.
Let $F \subset L_\infty(\mu)$ be an $N$-dimensional real or complex subspace. To make pointwise evaluation well defined, we fix finite-valued measurable representatives on $\Omega$ for a basis of $F$, and identify each $f \in F$ with the corresponding linear combination of these representatives throughout.

Given $p_0\in(0,1]$ and $\varepsilon \in (0, 1)$, we seek sampling points $\xi^1,\dots,\xi^m \in \Omega$ that simultaneously discretize the $L_p$ norm on $F$ for all ${p_0} \le p \le 2$ via equal-weighted sums:
\begin{equation}\label{mz}
  (1-\varepsilon)\|f\|_{L_p(\mu)}^p
  \le
  \frac{1}{m}\sum_{j=1}^m |f(\xi^j)|^p
  \le
  (1+\varepsilon)\|f\|_{L_p(\mu)}^p,
  \quad \forall\, f\in F,\ \forall\, {p_0}\le p\le 2.
\end{equation}
Our goal is to determine the asymptotically optimal sample size $m$ for an arbitrary $N$-dimensional subspace $F \subset L_\infty(\mu)$ satisfying a $(2,\infty)$-Nikolskii inequality. Our main result can be stated  as follows.

\begin{theorem}\label{thm:main}
Let $F\subset L_\infty(\mu)$ be an $N$-dimensional real or complex subspace of functions on $\Og$. Suppose that each function in $F$ is defined everywhere on $\Og$ and that, for some constant $K\ge 1$,
\begin{equation}\label{eq:nik}
    \sup_{x\in\Og} |f(x)| \le \sqrt{KN}\,\|f\|_{L_2(\mu)}
    \qquad \text{for all } f\in F.
\end{equation}
Then, for any $p_0\in(0,1]$ and $0<\varepsilon<1$, there exists a finite sequence of points $\xi^1,\ldots,\xi^m\in\Og$ (repetitions allowed) of length
\begin{equation}\label{eq:N}
 m\le C_{p_0}\mathcal A_{p_0}(\varepsilon)KN,
 \end{equation}
 such that \eqref{mz} holds simultaneously for every $p_0\leq p\leq 2$, where $C_{{p_0}}$ depends only on ${p_0}$, and  \[  
 \mathcal A_{p_0}(\varepsilon):=
 \begin{cases}
 \varepsilon^{-2/p_0}[\log(2/\varepsilon)]^{1/p_0},&0<p_0<1,\\
 \varepsilon^{-2}[\log(2/\varepsilon)]^3,& p_0=1.
 \end{cases}
\]
 
\end{theorem}

For the single-exponent statements below, when \(1<p<2\) we take
\(p_0=1\) and write \(\mathcal A_p(\varepsilon):=\mathcal A_1(\varepsilon)\).
For \(p=2\), set \(\mathcal A_2(\varepsilon):=\varepsilon^{-2}\).

An important application of Theorem~\ref{thm:main}
concerns the classical problem of almost-isometric embeddings of
$N$-dimensional subspaces of $L_p[0,1]$ into $\ell_p^m$.
This problem goes back to Johnson and Schechtman
\cite{JS82,Schechtman1987} (see \cite{JS} for a detailed discussion).
{For earlier bounds, see Bourgain, Lindenstrauss, and Milman
\cite{BLM}, Talagrand \cite{Tal90,Tal12}, and, for \(0<p<1\),
Schechtman and Zvavitch \cite{SZ} and Zvavitch \cite{Zvavitch2000}.
Lewis-weight row sampling was developed algorithmically by Cohen and
Peng \cite{CP}.}
Theorem~\ref{thm:main}, combined with
Lewis's change-of-density lemma {\cite{Lewis} (see also \cite[Lemma~7.1]{BLM})}{,
including its extension to \(0<p<1\) in \cite[Theorem~2.1]{SZ}}, implies that for every
$0<p<2$ and $0<\varepsilon<1$, each $N$-dimensional subspace
of $L_p[0,1]$ embeds linearly into $\ell_p^m$ with distortion at most
$1+\varepsilon$ and {$m\le C_p\mathcal A_p(\varepsilon)N$.}
Indeed, Corollary \ref{cor-6-2} below follows directly from Theorem~\ref{thm:main} and the standard change of density argument.

\begin{corollary}\label{cor-6-2}
Given any $N$-dimensional real or complex subspace $F\subset L_\infty(\mu)$ (whose functions are defined everywhere on $\Og$) and any $0<p\le 2$ and $0<\varepsilon<1$,
there exist points $\xi^1,\ldots,\xi^m\in\Og$ (repetitions allowed)
and weights $\lambda_1,\ldots,\lambda_m>0$ with
\[
 {m\le C_p\mathcal A_p(\varepsilon)N,}
\]
such that
\begin{equation}\label{6-22}
    (1-\varepsilon)\|f\|_{L_p(\mu)}^p \le \sum_{j=1}^m \lambda_j |f(\xi^j)|^p \le (1+\varepsilon)\|f\|_{L_p(\mu)}^p
    \qquad \text{for all } f\in F,
\end{equation}
{where $C_p$ depends only on $p$.}
\end{corollary}

{For fixed \(p\in[1,2]\), the weighted estimate \eqref{6-22}
is known with \(m\le C_p\varepsilon^{-2}N\).
At \(p=1\), this follows from Reis and Rothvoss \cite{RR};
for \(1<p<2\), Dai and Kosov \cite{DKweighted} obtain the bound
\(m\le C(p-1)^{-2}\varepsilon^{-2}N\); and at \(p=2\), the bound
follows from the sparsification theorem of Batson, Spielman, and
Srivastava \cite{BSS}.
These results allow unequal weights and concern a fixed exponent.
Theorem~\ref{thm:main} gives one equal-weight sampling sequence
simultaneously for all \(p\in[p_0,2]\) under \eqref{eq:nik},
while Corollary~\ref{cor-6-2} also covers \(0<p<1\).}


The crucial step in the proof of Theorem~\ref{thm:main} is establishing the following selection theorem, which is of independent interest.

\begin{theorem}[Selection theorem]\label{thm:below-sign}
Let $p_0\in(0,1]$ and $r, N \in \NN$. Assume that $v_1, \ldots, v_{2r} \in \R^N$ satisfy, for some constant $L \ge 2$,
\[
\max_{1 \le i \le 2r} \|v_i\|_2 \le 1 \qquad \text{and} \qquad \sum_{i=1}^{2r} v_i v_i^{\mathsf T} = L I_N.
\]
Then for every partition of $[2r] := \{1, 2, \ldots, 2r\}$ into pairwise disjoint two-point sets $J_1, J_2, \ldots, J_r$, there exists a subset $J \subset [2r]$ such that $|J \cap J_k| = 1$ for each $1 \le k \le r$, and such that for all $x \in \R^N$ and $p \in [p_0, 2]$,
\begin{equation}\label{eq:below-sign}
\left| \sum_{i \in J} |\langle v_i, x \rangle|^p - \f12 \sum_{i=1}^{2r} |\langle v_i, x \rangle|^p \right|
\le C_{p_0} {\rho_{p_0}(L)} \sum_{i=1}^{2r} |\langle v_i, x \rangle|^p,
\end{equation}
where $C_{p_0} > 0$ is a constant depending only on $p_0$, and
\[
{
\rho_{p_0}(L) :=
\begin{cases}
L^{-p_0/2}[\log(2L)]^{1/2}, & 0 < p_0 < 1, \\
L^{-1/2}[\log(2L)]^{3/2}, & p_0=1.
\end{cases}
}
\]
\end{theorem}

For the single exponent $p=2$, the conclusion of Theorem~\ref{thm:below-sign} holds with the sharper factor $L^{-1/2}$ in place of $\rho_{p_0}(L)$. This follows directly from the celebrated random-vector theorem~\cite[Theorem~1.4]{MSS}.

Several remarks are in order.

\begin{remark} {For $p_0=1$, the power two of $\varepsilon^{-1}$ in \eqref{eq:N} is optimal up to logarithmic factors in the range of growing dimensions. At $p=2$, using Bownik's selector theorem} \cite[Theorem~5.3 and Remark~5.5]{Bownik}, one may take $m\le C\varepsilon^{-2}KN$ for an absolute constant $C$ (see \cite[Theorem~1.1]{DRT}). The sample size estimate \eqref{eq:N} in Theorem~\ref{thm:main} is sharp in its dependence on $K$ and $N$ for a general $N$-dimensional subspace $F$ satisfying \eqref{eq:nik}. To see this, let $\mu$ be the probability measure on $\Og=\{1, 2, \ldots, N+1\}$ given by $\mu(\{j\})=\f{1}{KN}$ for $1\le j\le N$ and $\mu(\{N+1\})=\f{K-1}{K}$. Let $F=\sp\{\da_1,\ldots,\da_N\}$, where $\da_j$ is the Dirac function supported at $\{j\}$. Then  $F$ satisfies \eqref{eq:nik}, and moreover, the left-hand side of \eqref{mz} for all $f\in F$ implies that $\{1, 2,\ldots, N\}\subset \{\xi^1,\ldots,\xi^m\}$, whereas the right-hand side of \eqref{mz} for $f=\da_1$ yields $m\ge \f{KN}{1+\varepsilon}$.

\end{remark}

\begin{remark}
The weights in Corollary~\ref{cor-6-2} generally depend on $p$. For an arbitrary $N$-dimensional subspace $F$, it is impossible to choose a common set of sampling points and positive weights that simultaneously discretizes all $L_p$-norms for $1\le p\le 2$ with the number of sampling points bounded solely in terms of $N$ and $\varepsilon$. 
\end{remark}

\begin{remark}
The linear bound $m\le C KN$ for the sampling inequality \eqref{mz} in the case $p=2$, with $1-\varepsilon$ and $1+\varepsilon$ replaced by $c_1$ and $c_2 K$, respectively, was established under \eqref{eq:nik} by Limonova and Temlyakov~\cite{LT} using the breakthrough result of Marcus, Spielman, and Srivastava~\cite{MSS}. A refined argument can be found in \cite[Theorem~2.4]{Ko22}. {Related equal-weight sparsification results for normalized vector families were obtained by Friedland and Youssef~\cite{FY}.} A short proof of \eqref{mz} for $p=2$ with sample size $O(\varepsilon^{-2}KN)$, using Bownik's selector theorem, can be found in \cite[Theorem~1.1]{DRT}. For earlier discretization estimates under Nikol'skii inequalities, see {\cite{DKT,KKLT,Survey}}.
{For independent sampling, a bound of order \(KN\log(2N)\)
at fixed accuracy and fixed \(p_0\in(0,1]\), simultaneously for all
\(p\in[p_0,2]\), was obtained recently in \cite[Theorem~1.2]{DK}.}

\end{remark}

Throughout the paper, $\NN := \{1,2,\ldots\}$ and $[m] := \{1,\ldots,m\}$ for
$m \in \NN$. For a finite set $E$, {$|E|$ denotes} its cardinality
and $\1_E$ its indicator function. On $\R^d$, we use the Euclidean inner product
$\langle x, y\rangle = x \cdot y$, standard basis $e_1,\ldots,e_d$, unit sphere
$\SS^{d-1}$, $\ell_p$ (quasi-)norms $\|x\|_p$ ($0 < p \le \infty$), and support
$\supp x := \{i \in [d] : x_i \ne 0\}$. For a matrix $A$, $\|A\|_{\op}$ and
$\|A\|_{\Fr}$ denote its Euclidean operator and Frobenius norms; and $A \preceq B$ means that $B - A$ is positive
semidefinite.


The paper is organized as follows. In Section~\ref{sec:reductions}, we deduce
Theorem~\ref{thm:main} from Theorem~\ref{thm:below-sign} by iteratively halving
a large initial sampling set via paired selections. Maintaining
$L_2$-discretization at each step preserves the frame geometry required for the
next, while the relative errors accumulate geometrically down to the target
sample size $m$. Section~\ref{sec:below} proves Theorem~\ref{thm:below-sign}.
We first quantize the frame coefficients via a penalized integer minimization
problem. Subsection~\ref{sec:matrix} combines a bounded-degree matrix
approximation (via~\cite{Bownik}) with multiscale rounding to construct
the tent approximations in Lemma~\ref{lem:tent-approx}.
Subsection~\ref{sec-3-3} applies the asymmetric Lov\'asz local lemma~\cite{AS}
and integrates these approximations to obtain one paired signing for all
$p\in[p_0,2)$; continuity gives the endpoint $p=2$.

\section{Proof of Theorem~\ref{thm:main} assuming Theorem~\ref{thm:below-sign}}\label{sec:reductions}


In this section, we assume the selection theorem (Theorem~\ref{thm:below-sign}) and prove Theorem~\ref{thm:main}. It suffices to establish the result in the real case, as the complex case follows directly from it by the argument in \cite{DK}.
The phase-averaging identity used there holds for every \(p>0\),
so the same reduction preserves simultaneous discretization on \([p_0,2]\). Throughout this section we assume that $F\subset L_\infty(\mu)$ is an $N$-dimensional real subspace of real-valued functions satisfying \eqref{eq:nik}. Set $H=KN$, and fix $p_0\in(0,1]$ and $0<\varepsilon<1$. As in Section~\ref{sec:intro}, we use $p\in[{p_0},2]$ for the moment exponent and $m$ for the final sample size. For $x\in\R^N$ and $0<p\le\infty$, let $\|x\|_p$ denote the usual $\ell_p^N$ quasi-norm. For a measurable function $f:\Og\to\R$, an exponent $p\in[{p_0},2]$, and a sequence $\xi=(\xi^1,\ldots,\xi^M)\in\Og^M$ of sampling points (repetitions allowed), we write
\[
 \|f\|_p:=\|f\|_{L_p(\mu)} \qquad \text{and} \qquad
 \|f\|_{L_p^M(\xi)}:=\Bl(\frac{1}{M}\sum_{i=1}^M |f(\xi^i)|^p\Br)^{1/p}.
\]

Let $\vi_1,\ldots,\vi_N$ be an $L_2(\mu)$-orthonormal basis of $F$, and define $\Phi:\Og\to \R^N$ by
\[
 \Phi(\og)=\bigl(\vi_1(\og),\ldots,\vi_N(\og)\bigr)^{\mathsf T},
 \qquad \og\in\Og.
\]
Orthonormality and \eqref{eq:nik} yield
\begin{equation}\label{eq:eval}
 \int_{\Og}\Phi\Phi^{\mathsf T}\,d\mu=I_N
 \qquad \text{and} \qquad
 \sup_{\og\in\Og} \|\Phi(\og)\|_2\le\sqrt{H}.
\end{equation}
For $x\in\R^N$, define $f_x(\og)=\langle\Phi(\og),x\rangle=\sum_{j=1}^N x_j\vi_j(\og)$. By orthonormality,
\beq
 \|f_x\|_2=\|x\|_2 \qquad \text{for all } x\in \R^N.
\enq

The proof of Theorem~\ref{thm:main} proceeds via an iterative procedure. We start with an initial sequence of sampling points that simultaneously discretizes the $L_p$-norms across the entire range of exponents $p \in [p_0, 2]$. The length of this initial sequence could be very large. The key idea is to halve its length at each step while preserving its essential discretization properties.

We begin by constructing such an initial sequence of sampling points.

%
%
%
%

\begin{lemma}\label{lem:initial}
Under the assumptions and notation above, for every integer $m\ge 1$ and every $\delta>0$, there exist an integer $s\ge 1$ and a sequence $\xi=(\xi^1,\ldots,\xi^{M_0})\in\Og^{M_0}$ of $M_0:=2^s m$ points (repetitions allowed) such that
\begin{equation}\label{eq:initial}
 \Bl| \|f_x\|_p^p - \|f_x\|_{L_p^{M_0}(\xi)}^p \Br| \le \delta \|f_x\|_p^p
 \qquad \text{for all } p\in[{p_0},2] \text{ and } x\in\R^N.
\end{equation}
\end{lemma}

\begin{proof}
Let $\SS^{N-1}=\{x\in\R^N:\|x\|_2=1\}$. By $p$-homogeneity in $x$, it suffices to prove \eqref{eq:initial} for every unit vector $x\in\SS^{N-1}$. Note that \eqref{eq:nik} implies that for all $0<p\leq 2 \leq q\leq \infty$ and $f\in F$, 
\[
 \|f\|_q\le H^{\f{1}{p}-\f{1}{q}} \|f\|_p.
\]
Since $H\ge 1$, it follows  that for every $p\in[{p_0},2]$ and $x\in\SS^{N-1}$,
\beq\label{2-4-0}
 \sup_{\og\in\Og}|f_x(\og)|^p\le H^{p/2}\le H
 \qquad \text{and} \qquad
 H^{\f{{p_0}}{2}-1}\le H^{\f{p}{2}-1}\|f_x\|_2^p\le \|f_x\|_p^p.
\enq

Using \eqref{eq:eval}, for any $x,y\in\SS^{N-1}$ we have
\[
 \sup_{\og\in\Og}\bigl||f_x(\og)|-|f_y(\og)|\bigr|
 \le \sup_{\og\in\Og}|f_x(\og)-f_y(\og)|
 \le \sqrt{H}\,\|x-y\|_2.
\]
Since the map $(t,p)\mapsto t^p$ is uniformly continuous on $[0,\sqrt{H}]\times[{p_0},2]$, there exists a constant $\rho_0=\rho_0({p_0},H,\delta)\in(0,1)$ such that
\[
 \sup_{\og\in\Og}\Bl||f_x(\og)|^p - |f_y(\og)|^r\Br|
 \le \frac{\delta}{4H^{1-\f{{p_0}}{2}}}
\]
whenever $(p,x),(r,y)\in[{p_0},2]\times\SS^{N-1}$ satisfy
\[
 \rho\big((p,x),(r,y)\big):=\sqrt{H}\,\|x-y\|_2+|p-r|<\rho_0.
\]
By compactness, we may choose a finite $\f{\rho_0}{2}$-net $\{(p_j,x_j):1\le j\le J\}$ of $[{p_0},2]\times\SS^{N-1}$ with respect to the metric $\rho$. Then for every $(p,x)\in[{p_0},2]\times\SS^{N-1}$, there exists $j\in\{1,\ldots,J\}$ such that
\beq\label{2-4}
 \sup_{\og\in\Og}\Bl||f_x(\og)|^p - |f_{x_j}(\og)|^{p_j}\Br|
 \le \frac{\delta}{4H^{1-\f{{p_0}}{2}}}.
\enq

Let $\xi^1,\ldots,\xi^{M_0}\in\Og$ be independent random points with common distribution $\mu$, and set
\[
 Z_j=\frac{1}{M_0}\sum_{i=1}^{M_0}|f_{x_j}(\xi^i)|^{p_j},
 \qquad 1\le j\le J.
\]
Since $0\le |f_{x_j}(\xi^i)|^{p_j}\le H$ by \eqref{2-4-0}, independence gives
\[
 \E Z_j=\|f_{x_j}\|_{p_j}^{p_j}
 \qquad \text{and} \qquad
 \operatorname{Var}(Z_j)
 \le \frac{1}{M_0}\int_{\Og}|f_{x_j}(\og)|^{2p_j}\,d\mu(\og)
 \le \frac{H^2}{M_0}.
\]
Chebyshev's inequality and a union bound yield
\begin{align*}
 \Prob\left\{\max_{1\le j\le J}|Z_j-\E Z_j| > \frac{\delta}{2H^{1-\f{{p_0}}{2}}}\right\}
 &\le \sum_{j=1}^J \Prob\left\{|Z_j-\E Z_j| > \frac{\delta}{2H^{1-\f{{p_0}}{2}}}\right\}\\
 &\le \frac{4JH^{4-{p_0}}}{M_0\delta^2}.
\end{align*}
Choose an integer $s\ge 1$ large enough so that
\[
 M_0=2^s m \ge \frac{8JH^{4-{p_0}}}{\delta^2}.
\]
Then the event $E_J$ on which
\beq\label{2-5}
 \max_{1\le j\le J}|Z_j-\E Z_j| \le \frac{\delta}{2H^{1-\f{{p_0}}{2}}}
\enq
satisfies $\Prob(E_J)\ge \f{1}{2}>0$. In particular, there exists a deterministic realization $\xi=(\xi^1,\ldots,\xi^{M_0})\in\Og^{M_0}$ for which \eqref{2-5} holds.

For this sequence $\xi$ and any $(p,x)\in[{p_0},2]\times\SS^{N-1}$, pick $j\in\{1,\ldots,J\}$ satisfying \eqref{2-4}. Combining \eqref{2-4}, \eqref{2-5}, and $\E Z_j=\|f_{x_j}\|_{p_j}^{p_j}$, we obtain
\begin{align*}
 \Bl|&\|f_x\|_{L_p^{M_0}(\xi)}^p - \|f_x\|_p^p\Br|
 \le \frac{1}{M_0}\sum_{i=1}^{M_0}\Bl||f_x(\xi^i)|^p - |f_{x_j}(\xi^i)|^{p_j}\Br|
      +|Z_j-\E Z_j|\\
 &\qquad +\int_{\Og}\Bl||f_{x_j}(\og)|^{p_j} - |f_x(\og)|^p\Br|\,d\mu(\og)\le \frac{\delta}{H^{1-\f{{p_0}}{2}}} \le \delta\|f_x\|_p^p,
\end{align*}
where the last inequality uses \eqref{2-4-0}. This proves \eqref{eq:initial} for all $x\in\SS^{N-1}$.
\end{proof}

{
{For the remainder of this section, write
\[
 \rho_{p_0}(L)=L^{-\beta}[\log(2L)]^\gamma,\qquad
 (\beta,\gamma)=
 \begin{cases}
 (p_0/2,1/2),&0<p_0<1,\\
 (1/2,3/2),&p_0=1.
 \end{cases}
\]}

The crucial step in the iteration is the following lemma, which bounds the error incurred when halving a sampling sequence. The argument relies on the selection theorem, whose proof is deferred to {Section~\ref{sec:below}.}

\begin{lemma}\label{lem:one-step}
Assume that  \(M\ge4H\) is  an even integer, and 
\(\xi=(\xi^1,\ldots,\xi^M)\in\Omega^M\) is a sequence of $M$ points  satisfying 
\beq\label{2-7}
 \left|\|f_x\|_{L_p^M(\xi)}^p-\|f_x\|_p^p\right|
 \le\frac12\|f_x\|_p^p
 \qquad \text{for all $ x\in\R^N$ and $p\in[p_0,2]$}.
\enq
Then for every partition of \(\{1,\ldots,M\}\) into pairs, there is a set
\(J\) containing exactly one index from each pair such that the following estimate
 with
\(\xi_J=(\xi^i)_{i\in J}\) holds simultaneously for all $x\in \RR^N$ and $p\in [p_0, 2]$: 
\begin{equation}\label{eq:one-step-true}
 \left|\|f_x\|_{L_p^{M/2}(\xi_J)}^p-\|f_x\|_{L_p^M(\xi)}^p\right|
 \le C_{p_0}{\left(\frac HM\right)^\beta
        \left[\log\left(\frac MH\right)\right]^\gamma}\|f_x\|_p^p,
\end{equation}
where \(C_{p_0}\) depends only on \(p_0\).
\end{lemma}

\begin{proof}
Set \(\Phi_i=\Phi(\xi^i)\) and
\(S=M^{-1}\sum_{i=1}^M\Phi_i\Phi_i^{\mathsf T}\).
Then  \(x^{\mathsf T}Sx=\|f_x\|_{L_2^M(\xi)}^2\) and
 the hypothesis \eqref{2-7}  at \(p=2\) gives
\[
 \frac12 I_N\preceq S\preceq\frac32 I_N.
\]
In particular, \(S\) is positive definite. Define $v_i=(2H)^{-1/2}S^{-1/2}\Phi_i$ for $1\leq i\leq M$. 
Then
\[
 \|v_i\|_2\le\frac{\sqrt2\sqrt H}{\sqrt{2H}}=1,
 \  \   \text{and}\  \ 
 \sum_{i=1}^M v_iv_i^{\mathsf T}
 =\frac{M}{2H}S^{-1/2}SS^{-1/2}=LI_N,
\]
where $ L=\frac{M}{2H}\ge2$.
Moreover, for each $x\in \R^N$, 
\[  \langle v_i,\sqrt{2H}\,S^{1/2}x\rangle=f_x(\xi^i),\  \ i=1,\ldots, M.\]
Thus, 
applying Theorem~\ref{thm:below-sign} to these vectors $v_i$ and the prescribed
pairs, we obtain  a set \(J\subset \{1,\ldots, M\}\) containing exactly one index from each pair such that  for all \(x\in\R^N\) and \(p\in[p_0,2]\),
\[
 \left|\sum_{i\in J}|f_x(\xi^i)|^p
       -\frac12\sum_{i=1}^M|f_x(\xi^i)|^p\right|
 \le C_{p_0}{L^{-\beta}[\log(2L)]^\gamma}
       \sum_{i=1}^M|f_x(\xi^i)|^p.
\]
Multiplying by \(2/M\), and using $|J|=M/2$,  we obtain
\begin{align*}
 \left|\|f_x\|_{L_p^{M/2}(\xi_J)}^p-\|f_x\|_{L_p^M(\xi)}^p\right|
 &\le2C_{p_0}{L^{-\beta}[\log(2L)]^\gamma}\|f_x\|_{L_p^M(\xi)}^p\\
 &\le3C_{p_0}{L^{-\beta}[\log(2L)]^\gamma}\|f_x\|_p^p.
\end{align*}
This proves {\eqref{eq:one-step-true}}.
\end{proof}
\par}

{
\begin{proof}[Proof of Theorem~\ref{thm:main}]
Let $A = A(p_0, \varepsilon) \ge 4$ be a sufficiently large constant, depending only on $p_0$ and $\varepsilon$, to be specified below, and set $m = \lceil AH \rceil$.
Denote the constant in
Lemma~\ref{lem:one-step} by \(C_*=C_*(p_0)\), and put
\[ e_k=C_*{\left(\frac{H}{2^k m}\right)^\beta
            \left[\log\left(\frac{2^k m}{H}\right)\right]^\gamma},\qquad k\in\NN.
\]
Since \(H\ge1\), we have \(A\le m/H\le A+1\). Hence
\begin{align*}
 \sum_{k=1}^{\infty}e_k  &\le {C_*A^{-\beta}\sum_{k=1}^{\infty}2^{-k\beta}
        \bigl(\log(A+1)+k\log2\bigr)^\gamma
        \le C_{p_0}A^{-\beta}[\log(2A)]^\gamma.}
\end{align*}
We now specify the constant $A$ by
\begin{equation}\label{eq:choice-A}
 A = {D_{p_0}\varepsilon^{-1/\beta}[\log(2/\varepsilon)]^{\gamma/\beta},}
\end{equation}
where $D_{p_0} \ge 1$ is a constant depending only on $p_0$. Note that
\[ {A^{-\beta}[\log(2A)]^\gamma
  \le C_{p_0} D_{p_0}^{-\beta}(1+\log D_{p_0})^\gamma\varepsilon.}
\]
Since {$\lim_{D\to \infty} D^{-\beta}(1+\log D)^\gamma = 0$}, we may choose $D_{p_0}$ sufficiently large so that $A \ge 4$ and
\begin{equation}\label{2-10}
 \sum_{k=1}^\infty e_k \le \frac{\varepsilon}{4}.
\end{equation}

Applying Lemma~\ref{lem:initial} with $\delta = \varepsilon/8$ yields an integer $s \ge 1$ and a sequence $\xi^{(s)}$ of length $2^s m$ such that
\beq \label{2-11}
 \left|\|f_x\|_{L_p^{2^s m}(\xi^{(s)})}^p - \|f_x\|_p^p\right|
 \le \frac{\varepsilon}{8}\|f_x\|_p^p
 \qquad \text{for all } x \in \R^N \text{ and } p \in [p_0,2].
\enq
We now construct, by downward induction on $j = s, s-1, \ldots, 0$, sequences $\xi^{(j)}$ of length $2^j m$ such that for all $x \in \R^N$ and $p \in [p_0,2]$,
\beq \label{2-12}
 \left|\|f_x\|_{L_p^{2^j m}(\xi^{(j)})}^p - \|f_x\|_p^p\right|
 \le \left(\frac{\varepsilon}{8} + \sum_{k=j+1}^s e_k\right)\|f_x\|_p^p.
\enq
By  \eqref{2-10}, the right-hand side of \eqref{2-12} is bounded above by $\frac{3\varepsilon}{8}\|f_x\|_p^p$.

The  case $j = s$ holds by \eqref{2-11}. Now assume that \eqref{2-12} holds for some integer $1 \le j \le s$. Since $3\varepsilon/8 < 1/2$ and $2^j m \ge 2AH \ge 8H$, Lemma~\ref{lem:one-step} applies and yields a subsequence $\xi^{(j-1)}$ of $\xi^{(j)}$ of length $2^{j-1} m$ such that for all $x \in \R^N$ and $p \in [p_0, 2]$,
\begin{equation}\label{eq:induction-step}
 \left|\|f_x\|_{L_p^{2^{j-1} m}(\xi^{(j-1)})}^p - \|f_x\|_{L_p^{2^j m}(\xi^{(j)})}^p\right|
 \le e_j \|f_x\|_p^p.
\end{equation}
Combining \eqref{eq:induction-step} with the induction hypothesis via the triangle inequality establishes \eqref{2-12} for $j-1$, completing the induction.

Setting $j = 0$ in \eqref{2-12} gives a sequence $\xi^{(0)}$ of length $m$ with relative error at most $3\varepsilon/8 < \varepsilon$, which implies \eqref{mz}. Finally, {since $\varepsilon^{-1/\beta}[\log(2/\varepsilon)]^{\gamma/\beta}=\mathcal A_{p_0}(\varepsilon)$,} it follows from \eqref{eq:choice-A} that
\[
 m \le (A+1)H
 \le C_{p_0}{\mathcal A_{p_0}(\varepsilon)} KN.
\]
This proves \eqref{eq:N}. The complex case then follows from the reduction stated at the beginning of the section.

\end{proof}
\par}

\section{Proof of the selection theorem}\label{sec:below}

Fix $p_0\in(0,1]$,  vectors $v_1,\ldots,v_M\in\R^N$ with $M=2r$ satisfying the
assumptions of Theorem~\ref{thm:below-sign} for some $L\ge 2$, and a partition
of $[M]$ into pairs $J_1,\ldots,J_r$. Selecting one index from each pair to
form $J\subset[M]$ is equivalent to assigning signs
$\eta_1,\ldots,\eta_M\in\{-1,1\}$ that take opposite values on every pair $J_k$
(via $J=\{i\in[M]:\eta_i=1\}$), since
\[
 \sum_{i\in J}|\langle v_i,x\rangle|^p
 -\frac{1}{2}\sum_{i=1}^M|\langle v_i,x\rangle|^p
 =\frac{1}{2}\sum_{i=1}^M\eta_i|\langle v_i,x\rangle|^p.
\]
By continuity in $p$ for each fixed $x\in\R^N$, it suffices to find paired
signs $\eta_1,\ldots,\eta_M\in\{-1,1\}$ such that
\[
 \left|\sum_{i=1}^M\eta_i|\langle v_i,x\rangle|^p\right|
 \le C_{p_0}\rho_{p_0}(L)\sum_{i=1}^M|\langle v_i,x\rangle|^p
 \qquad\text{for all } x\in\R^N \text{ and } p\in[p_0,2).
\]
Throughout this section, all constants denoted by $C$ may depend on $p_0$, but
are independent of $N, M, L, x, p$, and all scale parameters; in particular, no
constant deteriorates as $p\uparrow 2$.

The proof proceeds in three stages. In Subsection~\ref{sec:quant}, we
construct penalized integer approximations to $x$ in the frame and obtain
energy and residual-count estimates uniform over $p\in[p_0,2)$.
In Subsection~\ref{sec:matrix}, we combine a bounded-degree matrix
approximation (Lemma~\ref{lem:bounded-degree}) with rounding of odd integer
coefficients (Lemma~\ref{lem:odd-rounding}) to approximate a fixed tent
function. Lemma~\ref{lem:tent-approx} summarizes the resulting counting,
support, and error bounds; its families are common to all normalized
vectors $x$ and all $p\in[p_0,2)$. In Subsection~\ref{sec-3-3}, we compare
these approximations at successive accuracies and apply the paired-signing
lemma (Lemma~\ref{lem:sign}) to all their differences at once. Integrating
the tent profiles then gives the moment estimates in
Theorem~\ref{thm:below-sign}.

%

\subsection{Penalized integer approximation and energy estimates}\label{sec:quant}
Fix $p \in [p_0, 2)$.
Set $$V = [v_1\ \cdots\ v_M]\in\R^{N\times M},\   \   \text{and}\  \     G = V^{\mathsf T} V=\big( v_i\cdot v_j\big)_{1\leq i, j\leq M}. $$
Then $V^\T x=(\la x, v_1\ra, \ldots, \la x, v_M\ra)^\T$ for all $x\in \R^N$, and the frame identity yields that 
$$V V^{\mathsf T} = L I_N,\    \  G^2 = L\cdot G\   \ \  \text{and}\  \   \  \la V^\T x, V^\T y\ra = L \la x, y\ra\   \ \text{for all $x, y\in \R^N$}. $$
Moreover,  $$ \norm{V}_{\op}^2 = 
\norm{G}_{\op} =\norm{VV^\T}_{\op}= L, $$
and for each integer $1\leq i\leq M$, 
\[\sum_{j=1}^M G_{ij}^2=\sum_{j=1}^M |v_i\cdot v_j|^2= L \norm{v_i}_2^2 \le L.
\]

Now we fix  {$x\in\R^N\setminus\{0\}$}.  By homogeneity, we may normalize $x$ so that $$\sum_{i=1}^M |\la x, v_i\ra|^p = L.$$
Set \(\alpha:=\min\{p_0/2,1/2\}\).
For $h>0$, define $J(h):=  \min_{n\in\Z^M} Q_h(n)$, where  $Q_h:\Z^M\to [0,\infty)$ is given by 
\[  Q_h(n)=\|x-hVn\|_2^2+2h^2\norm{n}_\al^\al=\Bl\|x-h\sum_{i=1}^M n_i v_i\Br\|_2^2+2h^2\norm{n}_\al^\al,\   \     \   \ n\in\Z^M.\]
Let $n_h\in\Z^M$ be the minimizer in the definition of $J(h)$.
Clearly, such a minimizer exists. Fix an enumeration of \(\Z^M\) and
let \(n_h\) be the first minimizer. Since \(h\mapsto Q_h(n)\) is continuous
for each \(n\), comparison of these countably many functions shows that
\(h\mapsto n_h\) is Borel measurable. 
We also set $$r_h:=x-hVn_h,\   \   \text{and}\   \    R_h:=V^{\mathsf T}r_h=\big( \la r_h, v_1\ra, \ldots, \la r_h, v_M\ra\big)^\T.$$
Then 
\[ J(h)=\|r_h\|_2^2 +2h^2 \|n_h\|_\al^\al =L^{-1}\| R_h\|_2^2 +2h^2 \|n_h\|_\al^\al.\]

\begin{lemma}
 For any $h>0$, we have
\begin{equation}\label{e:energybasic}
 \norm{R_h}_\infty\le3h/2,\qquad J(h)-J(h/2)\ge h^2\norm{n_h}_\al^\al.
\end{equation}

\end{lemma}
\begin{proof}
For any integer  $1\leq i\leq M$, let  \(\sigma_i=\sgn R_h(i)\). By minimality of
\(n_h\), the identity \(\langle r_h,v_i\rangle=R_h(i)\), and
\(\|v_i\|_2\le1\), we obtain
\begin{align*}
 0&\le Q_h(n_h+\sigma_i e_i)-Q_h(n_h)\\
  &=\|r_h-h\sigma_i v_i\|_2^2-\|r_h\|_2^2
     +2h^2\bigl(\norm{n_h+\sigma_i e_i}_\al^\al
                 -\norm{n_h}_\al^\al\bigr)\\
                 &\le-2h\sigma_i R_h(i)+h^2\|v_i\|_2^2+2h^2\le-2h|R_h(i)|+3h^2.
\end{align*}
This implies  \(|R_h(i)|\le3h/2\). Thus, 
\(\norm{R_h}_\infty\le3h/2\).

By definition, we have
\begin{align*}
 J(h/2)&=\min_{n\in\Z^M}Q_{h/2}(n)\le Q_{h/2}(2n_h)\\
 &=\left\|x-\frac h2V(2n_h)\right\|_2^2
       +2\left(\frac h2\right)^2\norm{2n_h}_\al^\al
       =\|r_h\|_2^2+2^{\alpha-1}h^2\norm{n_h}_\al^\al.
\end{align*}
It follows that 
\[
 J(h)-J(h/2)
 \ge\bigl(2-2^{\alpha-1}\bigr)h^2\norm{n_h}_\al^\al
 \ge h^2\norm{n_h}_\al^\al.
\]
This proves the lemma.
\end{proof}

{
For \(p_0\le p<2\), put
\[
 \kappa_p:=\int_1^L s^{-p}\,ds
 =\begin{cases}
 \dfrac{L^{1-p}-1}{1-p},&p\ne1,\\[5pt]
 \log L,&p=1.
 \end{cases}
\]
Keeping this expression explicit allows the estimates below to be
uniform in \(p\), including near \(p=1\).
We will use the elementary bounds:
\[
 \kappa_p\ge(L-1)L^{-p}\ge\tfrac12 L^{1-p}
 \qquad\text{and}\  \   \   \
 \kappa_p\ge\int_1^2s^{-2}\,ds=\tfrac12.
\]}

\begin{lemma}Let $p_0\leq p<2$. Then for every integer $k\ge 2$, we have 
\begin{align}
 I(k):&=\int_0^\infty h^{p-3}\bigl(J(h)-J(h/k)\bigr)\,dh
  \le \log k + C\kappa_p.\label{3-1-0}
\end{align}
\end{lemma}

\begin{proof}Changing variables \(h\mapsto kh\)
in the second term in the definition of $I(k)$ yields
\begin{align}
 I(k):& =(1-k^{p-2})\int_0^\infty h^{p-3}J(h)\,dh.\label{3-2-0}
\end{align}
We claim that  
\beq \label{3-3-0}\int_0^\infty h^{p-3}J(h)\,dh
\leq  \frac{1}{2-p}+\frac{3L^{1-p}}{p-\alpha}+3\int_1^L s^{-p}\,ds<\infty.
\enq
 Since \(p-\alpha\ge p_0/2\), \(L^{1-p}\le2\kappa_p\), and
\((1-k^{p-2})/(2-p)\le\log k\), \eqref{3-3-0} combined with
\eqref{3-2-0} gives \eqref{3-1-0}, with a constant depending only on \(p_0\).
 
 To prove \eqref{3-3-0}, for \(a \in \R\), we define \(Z(a)\) to  be a random variable taking values
\(\lfloor a\rfloor\) and \(\lfloor a\rfloor + 1\) with probabilities
\(1-\theta\) and \(\theta := a - \lfloor a\rfloor\), respectively.
Then \(\E Z(a) = a\), so \(Z(a)\) is the unbiased integer rounding of \(a\).
Since \(|Z(a)| = Z(a)\sgn(a)\) for \(a \neq 0\) and \(Z(0) = 0\) almost surely,
it follows that \(\E|Z(a)| = |a|\).
We claim that for every \(a \in \R\),
\beq\label{3-4}
 \operatorname{Var}(Z(a)) + 2\E|Z(a)|^\alpha \le 3\min\{|a|, |a|^\alpha\}.
\enq
Indeed, a direct calculation gives
\[
 \operatorname{Var}(Z(a)) = \E|Z(a) - a|^2 = \theta(1 - \theta).
\]
If \(a \ge 0\), then \(\theta = a - \lfloor a\rfloor \le |a|\), whereas if
\(a < 0\), then \(1 - \theta = (\lfloor a\rfloor + 1) - a \le |a|\).
In either case, \(\theta(1 - \theta) \le |a|\). Since also
\(\theta(1 - \theta) \le \f14\), it follows that
\[
 \operatorname{Var}(Z(a))
 \le \min\Bl\{|a|, \f14\Br\}
 \le \min\{|a|, 1\}
 \le \min\{|a|, |a|^\alpha\}.
\]
Next, because \(Z(a) \in \Z\) and \(0 < \alpha \le 1\), we have
\(|Z(a)|^\alpha \le |Z(a)|\), and hence \(\E|Z(a)|^\alpha \le \E|Z(a)| = |a|\).
On the other hand, H\"older's inequality yields
\[
 \E|Z(a)|^\alpha \le \bigl(\E|Z(a)|\bigr)^\alpha = |a|^\alpha.
\]
Thus \(\E|Z(a)|^\alpha \le \min\{|a|, |a|^\alpha\}\). Combining this with the
variance bound establishes \eqref{3-4}.

For any \(a\in\R^M\), let \(Z(a)=(Z_1(a_1),\ldots,Z_M(a_M))^{\mathsf T}\)
have independent coordinates $Z_i(a_i)$.  Then $\E Z(a)=a$, and  for every \(s>0\), 
\begin{align}\E\|VZ(a)- V a\|_2^2&=\E \Bl\|\sum_{i=1}^M (Z_i(a_i)-a_i) v_i\Br\|_2^2=  \sum_{i=1}^M \var\big(Z_i(a_i)\big) \|v_i\|_2^2\notag\\
&\leq \sum_{i=1}^M \min\{ |a_i|, |a_i|^\al\}.\label{3-5}
\end{align}
Thus, for every $s>0$ and $w\in\R^N$, using \eqref{3-4} and \eqref{3-5},  we obtain 
\begin{align}
 &\E\Bigl(\|w-sVZ(a)\|_2^2+2s^2\|Z(a)\|_\alpha^\alpha\Bigr)\notag\\
 &=\|w-sVa\|_2^2+s^2\Bl[ \E\|VZ(a)-V a\|_2^2 +2 \sum_{i=1}^M \EE \|Z_i(a_i)\|^\al\Br]    \nonumber\\
 &\le \|w-sVa\|_2^2+3s^2\sum_{i=1}^M\min\{|a_i|,|a_i|^\alpha\}.
 \label{e:round-master}
\end{align}

Set \(t = V^{\mathsf T}x\), and fix \(h>0\). Applying  \eqref{e:round-master} with \(w=x\), \(s=h\), and
\(a_i=\frac{t_i}{Lh}\1_{\{|t_i|>h\}}\) yields
\[J(h)\le\E Q_h(Z(a))\leq  \|x-hVa\|_2^2+3h^2\sum_{i=1}^M\min\{|a_i|,|a_i|^\alpha\}.\]
 Since $$ x=L^{-1}Vt=L^{-1}\sum_{i=1}^M t_i v_i\   \   \  \text{and}\  \   \   hV a =L^{-1} \sum_{i: |t_i|>h} t_i v_i,$$ we have
\[
 \|x-hVa\|_2^2=\Bigl\|\frac{1}{L}\sum_{i:\ |t_i|\le h}t_iv_i\Bigr\|_2^2
 \le \frac{1}{L}\sum_{i:\ |t_i|\le h}t_i^2,
\]
where the last step uses $ \|V\|_{\op}^2=L$.
Therefore,
\[
 J(h)\le  \frac{1}{L}\sum_{i:\  |t_i|\le h}t_i^2
     +3h^2\sum_{i:\  |t_i|>h}\min\left\{\frac{|t_i|}{Lh},
                                     \left(\frac{|t_i|}{Lh}\right)^\alpha\right\}.
\]
Multiplying by \(h^{p-3}\) and integrating over \(h\in(0,\infty)\) gives
\eq{&\int_0^\infty h^{p-3}J(h)\,dh\leq  \sum_{{i:\,t_i\ne0}}\f{ t_i^2} L \int_{|t_i|}^\infty h^{p-3}\, dh +3\sum_{{i:\,t_i\ne0}} \int_0^{|t_i|} h^{p-1} \min\left\{\frac{|t_i|}{Lh},\left(\frac{|t_i|}{Lh}\right)^\alpha\right\}\, dh\\
&=\sum_{{i:\,t_i\ne0}} \f {|t_i|^p}{ L(2-p)} +3 \sum_{{i:\,t_i\ne0}} \left(\Bl( \f {|t_i|}{L}\Br)^\al  \int_0^{|t_i|/L} h^{p-1-\al}\, dh +\f {|t_i|} L \int_{|t_i|/L}^{|t_i|} h^{p-2}\, dh \right).\\
}
Since  \(\sum_{i=1}^M|t_i|^p=\sum_{i=1}^M |\la x, v_i\ra|^p=L\), we obtain by direct calculations that 
\eq{\int_0^\infty h^{p-3}J(h)\,dh
 &\le\sum_{i=1}^M \f {|t_i|^p}{ L(2-p)}+ \sum_{i=1}^M \f {3(|t_i|/L)^p}{p-\al} + \sum_{i=1}^M \f {3 |t_i|^p} {L}\int_1^L s^{-p}\, ds\\
 &= \frac{1}{2-p}+\frac{3L^{1-p}}{p-\alpha}+3\int_1^L s^{-p}\,ds<\infty.
}
This proves the assertion \eqref{3-3-0}.
\end{proof}

\begin{lemma} {Let \(p_0\le p<2\) and $v\in (0, 1/2]$. }
 Then 
\begin{equation}
 \int_0^\infty \norm{n_{h}}_\al^\al h^{p-1}\,dh
 \le C\kappa_p , \label{e:cost}\end{equation}
 and
  \begin{equation}
 \int_0^\infty
 {\Bigl|\Bigl\{i\in[M]:\max\big\{|x\cdot v_i|,|R_{h}(i)|\big\}>vh\Bigr\}\Bigr|}
 h^{p-1}\,dh
 \le C{L}\kappa_p \,v^{-2}\log(2/v). \label{e:counts}
\end{equation}

\end{lemma}

\begin{proof}
First, we prove \eqref{e:cost}. By \eqref{e:energybasic},
\(h^2\|n_h\|_\alpha^\alpha \le J(h) - J(h/2)\).
Integrating against \(h^{p-3}\,dh\) and applying the bound on \(I(k)\) with {\(k=2\) in} \eqref{3-1-0} gives
\[
 \int_0^\infty \|n_h\|_\alpha^\alpha h^{p-1}\,dh \le I(2) \le C\kappa_p,
\]
which proves \eqref{e:cost}.

Next, we prove \eqref{e:counts}. Fix \(v \in (0,1/2]\). For \(h > 0\), define
\[
 T_h := \Bl\{i \in [M] : |R_h(i)| > vh\Br\},
\]
and define \(a = (a_1,\ldots,a_M)^\T \in \R^M\) by
\begin{equation}\label{3-10}
 a_i = L^{-1}\sgn(R_h(i))\1_{T_h}(i), \qquad 1 \le i \le M.
\end{equation}
Set \(k := \lceil 4/v \rceil\) and \(h' := h/k\). Then \(4/v \le k \le 4/v + 1 \le 5/v\), and hence
\[
 \frac{vh}{5} \le h' \le \frac{vh}{4} \qquad \text{and} \qquad \log k \le 2\log(2/v).
\]
Let \(\widehat n = k n_h + Z(a)\). Then
\[
 x - h' V\widehat n = r_h - h' V Z(a).
\]
Since \((h')^2 k^\alpha = h^2 k^{\alpha-2} \le h^2\) and \(\alpha \le 1\), we also have
\[
 2(h')^2\|\widehat n\|_\alpha^\alpha
 \le 2(h')^2\bigl(k^\alpha\|n_h\|_\alpha^\alpha + \|Z(a)\|_\alpha^\alpha\bigr)
 \le 2h^2\|n_h\|_\alpha^\alpha + 2(h')^2\|Z(a)\|_\alpha^\alpha.
\]
Applying \eqref{e:round-master} with \(w = r_h\) and \(s = h'\), we obtain
\begin{align*}
 \EE Q_{h'}(\widehat n)
 &\le \EE\bigl[\|r_h - h' V Z(a)\|_2^2 + 2(h')^2\|Z(a)\|_\alpha^\alpha\bigr]
      + 2h^2\|n_h\|_\alpha^\alpha \\
 &\le \|r_h - h' Va\|_2^2
      + 3(h')^2 \sum_{i=1}^M \min\{|a_i|, |a_i|^\alpha\}
      + 2h^2\|n_h\|_\alpha^\alpha.
\end{align*}
By \eqref{3-10}, \(|a_i| = 1/L \le 1\) for \(i \in T_h\) (and \(a_i = 0\) otherwise), so
\[
 \sum_{i=1}^M \min\{|a_i|, |a_i|^\alpha\}
 = \sum_{i \in T_h} |a_i|
 = \frac{|T_h|}{L}.
\]
It follows that
\begin{align*}
 J(h/k) \le \EE Q_{h'}(\widehat n)
 &\le 2h^2\|n_h\|_\alpha^\alpha + \|r_h - h' Va\|_2^2 + \frac{3(h')^2}{L}|T_h| \\
 &= J(h) - 2h'\langle r_h, Va\rangle + (h')^2\|Va\|_2^2 + \frac{3(h')^2}{L}|T_h|.
\end{align*}
Note that
\[
 \langle r_h, Va\rangle
 = \langle R_h, a\rangle
 = \sum_{i \in T_h} R_h(i) a_i
 = L^{-1}\sum_{i \in T_h} |R_h(i)|
 \ge \frac{vh}{L}|T_h|,
\]
and \(\|Va\|_2^2 \le L\|a\|_2^2 = |T_h|/L\). Thus,
\[
 J(h/k)
 \le J(h) - \frac{2h'vh - 4(h')^2}{L}|T_h|
 \le J(h) - \frac{v^2 h^2}{5L}|T_h|,
\]
where the last inequality uses \(4h' \le vh\) and \(h' \ge vh/5\). Rearranging gives
\[
 |T_h| \le \frac{5L}{v^2 h^2}\bigl(J(h) - J(h/k)\bigr).
\]
Integrating against \(h^{p-1}\,dh\) therefore yields
\[
 \int_0^\infty |T_h| h^{p-1}\,dh
 \le \frac{5L}{v^2} I(k)
 \le C L v^{-2}\bigl(\kappa_p + \log(2/v)\bigr)
 \le C L\kappa_p v^{-2}\log(2/v).
\]
Finally, the original coefficients contribute
\begin{align*}
 \int_0^\infty {\bigl|\{i \in [M] : |t_i| > vh\}\bigr|} h^{p-1}\,dh
 &= \sum_{i=1}^M \int_0^{|t_i|/v} h^{p-1}\,dh \\
 &= \sum_{i=1}^M \frac{|x \cdot v_i|^p}{p v^p}
  = \frac{L}{p v^p}
  \le \frac{L}{p_0 v^2}
  \le C L\kappa_p v^{-2}\log(2/v).
\end{align*}
Adding the two estimates proves \eqref{e:counts}.
\end{proof}

\subsection{Local approximations of the tent function}\label{sec:matrix}

We will prove a few crucial lemmas in this subsection. The first lemma is stated as follows.
\begin{lemma}[Bounded-degree matrix approximation]
\label{lem:bounded-degree}
Let \(H = (H_{ij}) \in \R^{m\times n}\) be a matrix with nonnegative entries such that every row and column sum is  at most $P$ for some $P>0$.
Then for every \(\delta \in (0, P]\), there exists a matrix
\(K \in \R^{m\times n}\) with nonnegative entries such that
\[
  \norm{H - K}_{\op} \le \delta
\]
and every row and column of \(K\) contains at most \(C(P/\delta)^2\) nonzero
entries. Here \(C\) is an absolute constant.
\end{lemma}

For the proof of Lemma \ref{lem:bounded-degree}, we need the following selection lemma, which follows directly  from Bownik's selector
theorem~\cite[Theorem~1.5]{Bownik}.

\begin{lemma}[{\cite[Theorem~1.5]{Bownik}}]\label{lem-3-5} Let \(\{u_e\}_{e\in E}\) be a finite sequence
of vectors in \(\R^d\) satisfying
\[
 S := \sum_{e\in E} u_e u_e^{\mathsf T},
 \qquad
 \max_{e\in E}\norm{u_e}_2^2 \le a
\]
for some \(a> 0\). Then  there exists a subset \(I \subset E\) such
that
\begin{equation}\label{e:ks}
 \Bl\|\sum_{e\in I} u_e u_e^{\mathsf T} - \f12S\Br\|_{\op}
 \le 2\sqrt{a\|S\|_{\op}} + a.
\end{equation}
\end{lemma}

To obtain \eqref{e:ks} when \(S\ne0\), add one zero vector if
necessary and partition the indices into pairs. Apply the cited theorem
to \(T_e=u_eu_e^{\mathsf T}/\|S\|_{\op}\), with parameter
\(a/\|S\|_{\op}\), and multiply its bound by \(\|S\|_{\op}\).

\begin{proof}[ Proof of Lemma \ref{lem:bounded-degree}]
Replacing \(H\) and \(\delta\) by \(P^{-1}H\) and \(P^{-1}\delta\), we may
assume without loss of generality that \(P = 1\) and \(\delta \in (0, 1]\).
Set \(w_* := \delta^2/2500\), and choose an integer \(s \ge 0\) so that
\(w_0 := 2^{-s}w_*\) satisfies \(w_0\sqrt{mn} \le \delta/2\). Define
\(H_0 \in \R^{m\times n}\) by rounding each entry of \(H\) down to a multiple
of \(w_0\):
\[
 (H_0)_{ij} := w_0\left\lfloor\f{H_{ij}}{w_0}\right\rfloor,
 \qquad 1 \le i \le m,\quad 1 \le j \le n.
\]
Then $$ 0 \le (H_0)_{ij} \le H_{ij}\  \text{ and}\  \   0 \le H_{ij} - (H_0)_{ij} < w_0\   \  \ \text{
for all \((i,j)\)}.$$
 In particular, every row and column sum of \(H_0\) is at
most \(1\), and
\[
 \norm{H - H_0}_{\op}
 \le \norm{H - H_0}_{\Fr}
 = \left(\sum_{i=1}^m\sum_{j=1}^n \bigl(H_{ij} - (H_0)_{ij}\bigr)^2\right)^{1/2}
 \le w_0\sqrt{mn}
 \le \f\delta2.
\]

Next, let \(e_1,\ldots,e_{m+n}\) be the standard basis of \(\R^{m+n}\).
Form a finite sequence \(\{u_\al\}_{\al\in I_0}\) of vectors in $\R^{m+n}$ by taking
\((H_0)_{ij}/w_0\) copies of \(\sqrt{w_0}(e_i+e_{m+j})\) for each
\((i,j)\in[m]\times[n]\). 
Define
\[
 S_0:=\sum_{\al\in I_0}u_\al u_\al^{\mathsf T}.
\]
For every \((i,j), (i',j')\in[m]\times[n]\), we have
\[ \big((e_{i'}+e_{m+j'})(e_{i'}+e_{m+j'})^\T \big)_{i, m+j} =(e_{i'}+e_{m+j'})_i \cdot (e_{i'}+e_{m+j'})_{m+j}=\da_{ii'}\da_{jj'}.\]
Thus,  the definition of  $S_0$ gives 
\[
 (S_0)_{i,m+j}
 =\sum_{i'=1}^m\sum_{j'=1}^n
   \frac{(H_0)_{i'j'}}{w_0}\,w_0\delta_{ii'}\delta_{jj'}
 =(H_0)_{ij}.
\]
This means that the upper-right \(m\times n\) block of \(S_0\) is \(H_0\).
Moreover, for any \(z=(x,y)\in\R^m\times\R^n\), we have 
\[
\begin{aligned}
 \ip{S_0z}{z}
 &=\sum_{\al\in I_0}|\ip{u_\al}{z}|^2=\sum_{i=1}^m\sum_{j=1}^n
   \frac{(H_0)_{ij}}{w_0}
   \bigl[\sqrt{w_0}(x_i+y_j)\bigr]^2\\
 &=\sum_{i=1}^m\sum_{j=1}^n (H_0)_{ij}(x_i+y_j)^2\le 2\sum_{i=1}^m x_i^2\sum_{j=1}^n(H_0)_{ij}
      +2\sum_{j=1}^n y_j^2\sum_{i=1}^m(H_0)_{ij}\\
 &\le 2\bigl(\norm{x}_2^2+\norm{y}_2^2\bigr).
\end{aligned}
\]
Since \(S_0\) is positive symmetric, this proves
\(\norm{S_0}_{\op}\le2\).

Third, set \(w_r:=2^rw_0=2^{r-s} w_\ast\) for \(0\le r\le s\). Then  \(w_s=w_*=\delta^2/2500\) and 
\[
 10\sum_{j=0}^{s-1}\sqrt{w_j}
 =10\sqrt{w_*}\sum_{k=1}^s2^{-k/2}
 <10(\sqrt2+1)\frac{\delta}{50}
 <\frac{\delta}{2}.
\]
Fix  the finite sequence  \(\{u_\al\}_{\al\in I_0}\)  of vectors constructed above. We now use Lemma \ref{lem-3-5} to construct inductively  nested index sets
\(I_0\supseteq I_1\supseteq\cdots\supseteq I_s\) such that for each integer $0\leq r \leq s$,
 the matrix
\[
 S_r:=2^r\sum_{\al\in I_r}u_\al u_\al^{\mathsf T},
 \]
 satisfies 
\begin{equation}\label{e:halving-ind}
 \norm{S_r-S_0}_{\op}
 \le10\sum_{j=0}^{r-1}\sqrt{w_j},
 \qquad\text{and}\qquad
 \norm{S_r}_{\op}<3.
\end{equation}
The case \(r=0\) follows from \(\norm{S_0}_{\op}\le2\).
Suppose that \(I_r\) has been chosen and \eqref{e:halving-ind} holds,
where \(r<s\). The scaled vectors
\(\{2^{r/2}u_\al\}_{\al\in I_r}\)  satisfy
\[S_r=\sum_{\al\in I_r} (2^{r/2} u_\al) (2^{r/2} u_\al)^\T\   \   \ \text{and}\   \  \ 
 \norm{2^{r/2}u_\al}_2^2=2^r\cdot2w_0=2w_r.
\]
Applying
Lemma \ref{lem-3-5} to this sequence with \(a=2w_r\) gives  a subset
\(I_{r+1}\subseteq I_r\) such that
\(S_{r+1}:=2^{r+1}\sum_{\al\in I_{r+1}}u_\al u_\al^{\mathsf T}\) satisfies 
\[
\begin{aligned}
 \norm{S_{r+1}-S_r}_{\op}
 &=2\left\|2^r\sum_{\al\in I_{r+1}}u_\al u_\al^{\mathsf T}
          -\frac12S_r\right\|_{\op}
 \le4\sqrt{2w_r\norm{S_r}_{\op}}+4w_r\\
 &\le4\sqrt{6w_r}+4w_r
 \le10\sqrt{w_r},
\end{aligned}
\]
where the last inequality uses  \(w_r\le w_*\le1/2500\) and
\(4\sqrt6+4/50<10\).
Consequently,
\[
 \norm{S_{r+1}-S_0}_{\op}
 \le\norm{S_{r+1}-S_r}_{\op}+\norm{S_r-S_0}_{\op}
 \le10\sum_{j=0}^{r}\sqrt{w_j}
 <\frac{\delta}{2},
\]
and 
\[
 \norm{S_{r+1}}_{\op}
 \le\norm{S_0}_{\op}+\norm{S_{r+1}-S_0}_{\op}
 <2+\frac{\delta}{2}\le\frac52<3.
\]
This completes the induction. In particular,
\(\norm{S_s-S_0}_{\op}<\delta/2\) and \(\norm{S_s}_{\op}<3\).

Finally, define \(K\in\R^{m\times n}\) to be the upper-right block of the $(m+n)\times (m+n)$ matrix \(S_s\); namely,
 $$K_{ij}=\ip{S_se_{m+j}}{e_i},\   \ (i,j)\in [m]\times [n].$$ The same block of \(S_0\)
is \(H_0\). Thus, for all \(x\in\R^m\) and \(y\in\R^n\),
\[
 \bigl|\ip{(K-H_0)y}{x}\bigr|
 =\bigl|\ip{(S_s-S_0)(0,y)}{(x,0)}\bigr|
 \le\norm{S_s-S_0}_{\op}\norm{x}_2\norm{y}_2.
\]
Taking the supremum over unit vectors gives
\[
 \norm{H-K}_{\op}
 \le\norm{H-H_0}_{\op}+\norm{H_0-K}_{\op}
 \le\frac{\delta}{2}+\norm{S_s-S_0}_{\op}
 <\delta.
\]

It remains to count the nonzero entries of \(K\). For each
\((i,j)\in[m]\times[n]\), define
\[ \mathcal{U}_{i,j}:=\Bl\{\al\in I_s:
             u_\al=\sqrt{w_0}(e_i+e_{m+j})\Br\},\]
             and let $ m_{ij}:={|\cU_{i,j}|}$.
By the definition of \(S_s\),
\[
 K_{ij}=2^s \sum_{(i',j')\in [m]\times [n]} \sum_{\al\in {\cU_{i',j'}}} w_0 \da_{ii'}\da_{jj'}=
 2^sw_0m_{ij}=w_*m_{ij}\ge0.
\]
In particular, this implies that every nonzero entry of \(K\) is at least \(w_*\).
We also claim that for each $(i,j)\in[m]\times [n]$,
\beq\label{3-13} (S_s)_{ii}
  =\sum_{\ell=1}^n K_{i\ell},\   \ \text{and}\   \ 
 (S_s)_{m+j,m+j}
 =\sum_{\ell=1}^m K_{\ell j}.
 \enq

{To see this}, we write 
\[
 S_s=w_*\sum_{a=1}^m\sum_{b=1}^n
 m_{ab}(e_a+e_{m+b})(e_a+e_{m+b})^{\mathsf T}.
\]
For \(i\in[m]\), using \(K_{ab}=w_*m_{ab}\), we have
\[
 (S_s)_{ii}
 =w_*\sum_{a=1}^m\sum_{b=1}^n m_{ab}\delta_{ia}^{\,2}
 =w_*\sum_{b=1}^n m_{ib}
 =\sum_{b=1}^n K_{ib}.
\]
Similarly, for \(j\in[n]\),
\[
 (S_s)_{m+j,m+j}
 =w_*\sum_{a=1}^m\sum_{b=1}^n m_{ab}\delta_{jb}^{\,2}
 =w_*\sum_{a=1}^m m_{aj}
 =\sum_{a=1}^m K_{aj}.
\]
This proves the assertion \eqref{3-13}.

Now using \eqref{3-13}, we obtain 
\[
 \sum_{j=1}^nK_{ij}=(S_s)_{ii}\le\norm{S_s}_{\op}<3,
 \qquad
 \sum_{i=1}^mK_{ij}=(S_s)_{m+j,m+j}\le\norm{S_s}_{\op}<3.
\]
It follows that
\[
 {\Bl|\Bl\{j:K_{ij}\ne0\Br\}\Br|}={\Bl|\Bl\{j: K_{ij}\ge w_\ast\Br\}\Br|} \le\frac{3}{w_*}=7500\,\delta^{-2},\]
 and\[
 {\Bl|\Bl\{i:K_{ij}\ne0\Br\}\Br|}={\Bl|\Bl\{i:K_{ij}\ge w_\ast\Br\}\Br|}\le\frac{3}{w_*}=7500\,\delta^{-2}.
\]
This proves the lemma with \(C=7500\).
\end{proof}

For the formulation of the next lemma, we introduce two notions. First, given \(n \in \Z^m\), we say that \(n' \in \Z^m\) is a \emph{coordinatewise
rounding} of \(\f n2\) if   $\Bl\|n'-\f n2\Br\|_\infty \leq \f12$.
Second, we say that {a set} $\cW \subset \R^r \setminus \{0\}$ and a positive-integer-valued function $d \colon \cW \to \NN$ satisfy the \emph{counting condition} if
\begin{equation}\label{e:count-weight}
  {\Bl|\Bl\{W \in \cW : i \in \supp W,\ d(W) \le \ell\Br\}\Br|} \le 2^{\ell+1}
  \qquad \text{for all } i \in [r] \text{ and } \ell \in \NN.
\end{equation}

\begin{lemma}[Rounding the odd coefficients]\label{lem:odd-rounding}
Let $A \in \R^{r\times m}$ have row and column  $\ell_2$-norms at most $\sqrt{P}$ for some $P \ge 2$.
 Then there exist a
finite subset  \(\cW \subset \R^r \setminus \{0\}\) and a weight function
\(d \colon \cW \to \NN\) satisfying the counting condition \eqref{e:count-weight}, both depending only on \(A\) and \(P\), with the following property.
For every \(0 < \alpha \le 1\) and every \(n \in \Z^m\) with $k$ odd
coordinates, there exist a coordinatewise rounding \(n' \in \Z^m\) of \(\f n2 \)
and vectors \(c, e, z \in \R^r\) such that
\begin{equation}\label{e:rounding-identity}
 An = 2An' + c + e + z
\end{equation}
and 
\begin{equation}\label{e:step}
 \|n'\|_\alpha^\alpha \le 2^{-\alpha}\|n\|_\alpha^\alpha, \qquad
 \|e\|_\infty \le 1, \qquad
 \|z\|_2 \le C\sqrt{k}.
\end{equation}
Moreover, $c = \sum_{\nu=1}^{q} c_\nu$ for some integer $0 \le q \le k$ and vectors $c_1, \ldots, c_q \in \cW$ with pairwise disjoint supports satisfying
\[
  \sum_{\nu=1}^{q} |\supp c_\nu| \le C P^2 k
  \qquad\text{and}\qquad
  \sum_{\nu=1}^{q} d(c_\nu) \le C k \log P.
\]
Here $C > 0$ is an absolute constant.\end{lemma}
\begin{proof}The proof is very long, so we 
 divide it into four steps. The first two steps construct the subset 
\(\cW\subset \R^r\setminus\{0\}\) and the associated weight function  \(d: \cW\to \NN\) depending  only on \(A\) and \(P\), and verify the
counting bound \eqref{e:count-weight}. {Step 3 decomposes the matrix according to the odd coordinates
of \(n\), and Step 4 constructs the required rounding and error vectors.}\\

\medskip\noindent\emph{Step 1. The bounded-degree graph and the set \(\cW\).}\\

Let \(H := A^{\circ 2} = (A_{ij}^2) \in \R^{r\times m}\). By hypothesis, and Lemma~\ref{lem:bounded-degree} applied to  $\da=1$,  there exists  a matrix \(K \in \R^{r\times m}\) with nonnegative entries  such that
\(\|H - K\|_{\op} \le 1\) and every row and column of \(K\) has at most \(D\)
nonzero entries, where \(D \in \NN\) satisfies \(D \le C_0 P^2\) for an
absolute constant \(C_0\).

Let \(\Gamma\) be the bipartite graph with bipartition $([r], [m])$ in which $i\in [r]$ and $j\in [m]$ are adjacent if and only if $K_{ij} \neq 0$. Here  vertices in  $[r]$ and $[m]$ represent the rows and columns of $K$, respectively.
  Define a graph \(\cG\) on the column
set \([m]\) by joining two distinct columns \(j, j' \in [m]\) whenever they
share a row neighbor in \(\Gamma\) (that is, \(K_{ij} K_{ij'} \ne 0\) for some \(i \in [r]\)).  Since every row and column of $K$ has at most $D$ nonzero entries, $\mathcal{G}$ has maximum degree at most $D(D - 1) \le D^2$.

A vertex subset $S$ of a graph is connected  if any two distinct vertices in $S$ are joined by a path within $S$.
For each  nonempty connected subset \(J \subset [m]\) of  \(\cG\) and
each sign vector \(\sigma = (\sigma_j)_{j\in J} \in \{-1, 1\}^J\), define
the row neighborhood \(U_J \subset [r]\) and the vector
\(W_{J,\sigma} \in \R^r\) by
\[
 U_J := \Bl \{i \in [r]:\   K_{ij} \ne 0 \  \   \text{for some $j\in J$}\Br\},\]
 and\[
 W_{J,\sigma}(i) := \1_{U_J}(i)\sum_{j\in J} A_{ij}\sigma_j,\   \  i \in [r].
\]
Let
\[ \cW : =\Bl\{ W_{J,\sa}:\   \  \text{$J\subset [m]$ is connected in $\mathcal{G}$},\  \ \sa\in \{\pm 1\}^J\Br\}\mathbin{\Big\backslash}  \{0\}.\]

\vspace{3mm}

\medskip\noindent\emph{Step 2. Weights \(d(W)\) and the counting bound \eqref{e:count-weight}.}\\

We first estimate the number of  the vectors $W_{J,\sa}$ that can be represented using a fixed number
of columns. Fix a row \(i\in[r]\) and an integer \(s\ge1\). Assume that 
\(W_{J,\sigma}\ne0\), \(i\in\supp W_{J,\sigma}\), and $J$ is a connected set of $s$ columns. Since $\supp W_{J,\sigma}\subset U_J$,  there exists  \(j_0\in J\)  such that \(K_{ij_0}\ne0\),
and there are at most \(D\) choices for \(j_0\).

For each fixed \(j_0\in J\), choose a spanning tree \(T\) on \(J\) rooted at
\(j_0\), which  connects all \(s\) vertices of \(J\) using \(s-1\)
edges and contains no cycles.  Starting at \(j_0\),
walk along a branch to an unvisited child, recursively explore its subtree, and then return to its parent. Continuing in this way
visits every vertex of \(T\) and returns to \(j_0\). This walk traverses
each tree edge  twice, once away from $j_0$  (an outward step, denoted $\mathrm{O}$) and once toward it (a return step, denoted $\mathrm{R}$).
 Its pattern is therefore a sequence of $s-1$ symbols $\mathrm{O}$ and $s-1$ symbols $\mathrm{R}$ (such as $\mathrm{OOROR}\cdots\mathrm{R}$).

Each return step is uniquely determined by the preceding steps, whereas each outward step has at most $D^2$ choices. Since there are at most $\binom{2s-2}{s-1}$ patterns specifying which $s - 1$ of the $2s - 2$ steps are outward, the number of such walks is at most
\[
 \binom{2s-2}{s-1}(D^2)^{s-1}
 \le (4D^2)^{s-1}.
\]

Every connected set \(J\) of size \(s\) containing \(j_0\) admits such a walk, which uniquely determines \(J\) as its set of visited vertices. Hence there are at most \((4D^2)^{s-1}\) such sets \(J\) (including \(s=1\), where the tree consists only of \(j_0\), the walk has length zero, and the bound is \(1\)).

For each \(J\) of size \(s\), there are \(2^s\) sign assignments on \(J\). Including the at most \(D\) choices for \(j_0\), we obtain 
\beq\label{3-17}
  {\Bl|\Bl\{W_{J,\sigma} \in \cW : |J| = s,\ i \in \supp W_{J,\sigma}\Br\}\Br|}
  \le D(4D^2)^{s-1}2^s
  \le (8D^2)^s.
\enq

Set \(b := \lceil \log_2(8D^2) \rceil \ge 1\). For \(W \in \cW\), define
\begin{equation}\label{e:def-dW}
  d(W) := b \min\Bl\{|J| :   W = W_{J,\sigma}\  \ \text{for a connected  \(J \subset [m]\)  and some $\sa\in \{\pm 1\}^J$ } \Br\},
\end{equation}
where the minimum ranges over all representations from Step 1. Since every \(W \in \cW\) admits at least one such representation with \(|J| \ge 1\), the weight \(d(W)\) is a well-defined positive integer, proportional to the minimum number of columns needed to represent \(W\). Since  \(D \le C_0 P^2\), and \(P \ge 2\),  it follows that  every \(W_{J,\sigma} \in \cW\) satisfies
\begin{equation}\label{e:weight-bound-J}
  d(W_{J,\sigma}) \le b|J| \le C|J|\log(P).
\end{equation}

Finally, fix \(i \in [r]\) and \(\ell \in \NN\). If \(W \in \cW\) satisfies \(i \in \supp W\) and \(d(W) \le \ell\), then \(W\) has a representation with \(s \le \lfloor \ell/b \rfloor\) columns. Summing the bound in \eqref{3-17}  over \(1 \le s \le \lfloor \ell/b \rfloor\)  gives
\begin{align*}
  {\Bl|\Bl\{W \in \cW : i \in \supp W,\ d(W) \le \ell\Br\}\Br|}
  &\le \sum_{s=1}^{\lfloor \ell/b \rfloor} (8D^2)^s \le \sum_{s=1}^{\lfloor \ell/b \rfloor} 2^{bs}
  \le \sum_{j=1}^{\ell} 2^j
  < 2^{\ell+1}.
\end{align*}
 This proves \eqref{e:count-weight}.\\

\medskip\noindent\emph{Step 3: Matrix splitting and the off-block norm bound.}\\

Given a set $E$ of rows or columns, we denote by $P_E$ the coordinate projection that retains the coordinates in $E$ and sets all others to zero. If $I \subset [r]$ and $J \subset [m]$, then for any $M \in \R^{r \times m}$, the matrix $P_I M P_J$ agrees with $M$ on the rectangle $I \times J$ and is zero elsewhere; namely,
\[
(P_I M P_J)_{ij} = \begin{cases}
M_{ij} & \text{if } (i, j) \in I \times J, \\
0 & \text{otherwise.}
\end{cases}
\]

Fix \(n\in\Z^m\), and let
$
 S:=\{j\in[m]:n_j\text{ is odd}\}.
$
Then $ |S|=k$.
Partition \(S\) into its connected components \(J_1,\ldots,J_s\)
{in the subgraph of \(\cG\) induced by \(S\)}. Their row neighborhoods \(U_{J_1},\ldots,U_{J_s}\) are
pairwise disjoint, and the rectangles \(U_{J_\nu}\times J_\nu\) are pairwise disjoint subsets of $[r]\times S$. Set $\cU=([r]\times S)\setminus \cup_{v=1}^s (U_{J_v}\times J_v)$.

Define 
\[
 A_{\rm off}:=AP_S-\sum_{\nu=1}^sP_{U_{J_\nu}}AP_{J_\nu}.
\]
Then 
\eq{ (A_{\rm off})_{ij}&=A_{ij}  \text{ if $(i,j)\in \cU$}\   \ \text{and}\   \   \ (A_{\rm off})_{ij}=0\   \ \text{otherwise}.}
  Since \(H=A^{\circ2}\), we also have
\beq \label{3-20}
 H_{\rm off}=HP_S-\sum_{\nu=1}^sP_{U_{J_\nu}}HP_{J_\nu}=A_{\rm off}^{\circ2}.
\enq
By the definition of \(U_{J_\nu}\), every nonzero entry of \(K\) in
a column of \(J_\nu\) lies in a row of \(U_{J_\nu}\), implying  $$\supp (KP_S)\subset \bigcup_{v=1}^s (U_{J_v}\times J_v).$$
Thus, 
\beq\label{3-21}
 KP_S-\sum_{\nu=1}^sP_{U_{J_\nu}}KP_{J_\nu}=0.
\enq

Set \(B:=(H-K)P_S\). Then \(\|B\|_{\op}\le\|H-K\|_{\op}\le1\),
and combining \eqref{3-20} with \eqref{3-21} gives
\begin{align*}
 H_{\rm off}
 &=(H-K)P_S-\sum_{\nu=1}^sP_{U_{J_\nu}}(H-K)P_{J_\nu}=B-\sum_{\nu=1}^sP_{U_{J_\nu}}BP_{J_\nu}.
\end{align*}
Here we used \(P_SP_{J_\nu}=P_{J_\nu}\), since \(J_\nu\subset S\).

For every \(a\in\R^m\), disjointness of the row sets gives
\begin{align*}
 \left\|\sum_{\nu=1}^sP_{U_{J_\nu}}BP_{J_\nu}a\right\|_2^2
 &=\sum_{\nu=1}^s\|P_{U_{J_\nu}}BP_{J_\nu}a\|_2^2
 \le\|B\|_{\op}^2\sum_{\nu=1}^s\|P_{J_\nu}a\|_2^2
 \le\|a\|_2^2.
\end{align*}
 Consequently, the triangle inequality gives
\begin{equation*}
 \|H_{\rm off}\|_{\op}
 \le\|B\|_{\op}
   +\left\|\sum_{\nu=1}^sP_{U_{J_\nu}}BP_{J_\nu}\right\|_{\op}
 \le2.
\end{equation*}

In summary, in this step, we have shown that 
\beq\label{e:pinch}
AP_S=A_{\rm off}+\sum_{\nu=1}^s P_{U_{J_\nu}}AP_{J_\nu},  \  \ A_{\rm off}^{\circ2}=H_{\rm off} \   \  \ \text{and}\  \  \|H_{\rm off}\|_{\op}\leq {2}.\enq

\medskip\noindent\emph{Step 4: Randomized rounding and the error estimates.}\\

 Let \(\sigma=(\sa_1, \ldots, \sa_m)\in\R^m\) be a random vector such that $\sa_j=0$ for $j\notin S$, and the coordinates $\sa_j$, $j\in S$ are IID  $\pm 1$-valued random variables with mean zero.  Write $$X:=A_{\rm off}\sigma=(X_1, X_2, \ldots, X_r),\   \  \ \text{where}\   \  X_i=\sum_{j\in S}(A_{\rm off})_{ij}\sigma_j.
$$
Then for each $i\in [r]$, 
\begin{align*}
 \E X_i^4&=\EE\Bl|\sum_{j\in S} (A_{\rm off})_{ij} \sa_j \Br|^4
 =\sum_{j\in S}(A_{\rm off})_{ij}^4
   +6\sum_{\substack{j,j'\in S\\j<j'}}
      (A_{\rm off})_{ij}^2(A_{\rm off})_{ij'}^2\\
 &\leq 3\sum_{j,j'\in S}
      (A_{\rm off})_{ij}^2(A_{\rm off})_{ij'}^2 =3\left(\sum_{j\in S}(A_{\rm off})_{ij}^2\right)^2
  =3(H_{\rm off}\1_S)_i^2,
\end{align*}
where the last step uses \(H_{\rm off}=A_{\rm off}^{\circ2}\).
Summing over the rows and using \eqref{e:pinch} and \(|S|=k\), we obtain
\[\EE\|X\|_4^4=
 \sum_{i=1}^r \E X_i^4
 \le3\|H_{\rm off}\1_S\|_2^2
 \le3\|H_{\rm off}\|_{\op}^2\|\1_S\|_2^2
 \le12k.
\]
Thus, there is  a realization of \(\sigma\) for which
$$\sum_{i=1}^r X_i^4\le12k .$$ 
Below we fix such a realization $\sa$.

Both \((n-\sigma)/2\) and \((n+\sigma)/2\) are coordinatewise roundings
of \(n/2\). Since \(\sigma_j=0\)
outside \(S\) and $n_j$ is an odd integer when $j\in S$, we have 
\(|n_j|\ge|\sigma_j|\) for every \(j\in [m]\). Furthermore, 
\[
 \frac{|n_j-\sigma_j|+|n_j+\sigma_j|}{2}=|n_j|\  \   \   \ \text{for all $j\in [m]$}.
\]
Now fix \(0<\alpha\le1\). By concavity of \(t\mapsto t^\alpha\)
on \([0,\infty)\),
\begin{align*}
 \frac12&\left(
   \left\|\frac{n-\sigma}{2}\right\|_\alpha^\alpha
  +\left\|\frac{n+\sigma}{2}\right\|_\alpha^\alpha\right)
 =2^{-\alpha}\sum_{j=1}^m
    \frac{|n_j-\sigma_j|^\alpha+|n_j+\sigma_j|^\alpha}{2}\\
 &\le2^{-\alpha}\sum_{j=1}^m
    \left(\frac{|n_j-\sigma_j|+|n_j+\sigma_j|}{2}\right)^\alpha
 =2^{-\alpha}\|n\|_\alpha^\alpha.
\end{align*}
Thus, either 
\[\left\|\frac{n-\sigma}{2}\right\|_\alpha^\alpha\leq 2^{-\alpha}\|n\|_\alpha^\alpha\   \   \ \text{or}\  \  \ 
  \left\|\frac{n+\sigma}{2}\right\|_\alpha^\alpha\leq 2^{-\alpha}\|n\|_\alpha^\alpha.
  \]
  Without loss of generality, we may assume that 
\[\left\|\frac{n-\sigma}{2}\right\|_\alpha^\alpha\leq 2^{-\alpha}\|n\|_\alpha^\alpha,\]
since otherwise we replace $\sa$ by $-\sa$ and $X$ by $-X$. Thus, 
 $n':=\frac{n-\sigma}{2}\in \Z^m$ is a coordinate rounding of $\f n2$ satisfying   \[
 \|n'\|_\alpha^\alpha\le2^{-\alpha}\|n\|_\alpha^\alpha,\  \ \text{and}
 \qquad \sum_{i=1}^r X_i^4\le12k.
\]

Since $\sa=n-2n'$ is supported in $S$, the decomposition \eqref{e:pinch} in Step 3  gives
\[ A(n-2n')=AP_S \sa =A_{\rm off} \sa +\sum_{v=1}^s P_{U_{J_v}} A P_{J_v} \sa.\]
Thus, setting $c:=\sum_{\nu=1}^s c_\nu$ with 
\[
 c_\nu:=P_{U_{J_\nu}}AP_{J_\nu}\sigma, \quad  1\le\nu\le s,
 \]
we obtain 
\[ An=2An'+A_{\rm off} \sa +\sum_{v=1}^s P_{U_{J_v}} A P_{J_v} \sa ={2An'+c+X}.\]

Next, we separate \(X\) into a bounded vector \(e\) and a remainder \(z\) by
truncating each coordinate at magnitude \(1\); namely, $X=e+z$, where, for  $ i\in[r]$, 
\eq{
 e_i:&=\sgn(X_i)\min\{|X_i|,1\},\\
  z_i :& =\sgn(X_i)\big (|X_i|-\min\{|X_i|,1\}\big)=\sgn(X_i) \big(|X_i|-1\big)_+.}
Then   \[ An=2An'+c+e+z,\   \   \  \|e\|_\infty\le1,\]
and moreover,  the fourth-power bound gives
\[
 \|z\|_2^2
 =\sum_{i=1}^r(|X_i|-1)_+^2
 \le\sum_{i=1}^r|X_i|^4
 \le12k.
\]
 Thus, all the
estimates in \eqref{e:step} hold.

It remains to verify the support and weight bounds for \(c\).
By the definition in Step 1,
\[
 c_\nu=W_{J_\nu,\sigma|_{J_\nu}}\   \   \ \text{and}\  \  \ 
 \supp c_\nu\subseteq U_{J_\nu}.
\]
Thus, the  vectors $c_\nu$  have
pairwise disjoint supports,  $$\{ c_\nu: \  \ 1\leq \nu\leq s\}\setminus \{0\}\subset \cW,$$
and moreover, by \eqref{e:def-dW}, $$d(c_\nu)\leq b|J_\nu|\leq C(\log P)\,  |J_\nu|,\   \ \text{for all $\nu\in[s]$}\  \ {\text{ with }c_\nu\ne0}.$$ 
 Since each column has at most \(D\) row neighbors, and the sets \(J_\nu\) partition
\(S\),  it follows that 
\[ |U_{J_\nu}|\le D|J_\nu|\   \ \text{for all}\  \  1\leq \nu\leq s,\ \ \text{and}\ \ \sum_{\nu=1}^s|J_\nu|=k.\]
 Consequently,
\[ \sum_{\nu:\,c_\nu\ne0}|\supp c_\nu|
 \le D\sum_{\nu=1}^s|J_\nu|
  =Dk\le C_0P^2k,\]
  and \[
 \sum_{\nu:\,c_\nu\ne0}d(c_\nu)
 \le C\log P\sum_{\nu=1}^s|J_\nu|
  =Ck\log P.
\]
Discarding the zero terms and relabeling leaves \(q\le s\le k\)
vectors with all the required properties.
\end{proof}

We retain the frame notation of Subsection~\ref{sec:quant}. For
\(x\in\R^N\), put \(t=V^{\mathsf T}x\), and define
\[
 \psi(s):=\bigl(1-\bigl||s|-2\bigr|\bigr)_+,
 \qquad
 F_b(i):=\psi(t_i/b),
 \qquad b>0,\quad i\in[M].
\]
The function \(\psi\) is even and \(1\)-Lipschitz, takes values in
\([0,1]\), and vanishes for \(|s|\le1\) and \(|s|\ge3\).

\begin{center}
\begin{minipage}{0.85\linewidth}
\centering
{%
\setlength{\unitlength}{11mm}%
\begin{picture}(8.8,3.05)(-4.4,-0.35)
 \thinlines
 \put(-4,0){\vector(1,0){8.15}}
 \put(0,-0.08){\vector(0,1){2.65}}
 \put(4.27,0){\makebox(0,0)[l]{$s$}}
 \put(0.17,2.52){\makebox(0,0)[l]{$\psi(s)$}}
 \put(-0.06,2){\line(1,0){0.12}}
 \put(-0.15,2){\makebox(0,0)[r]{$1$}}
 \put(-3,0){\line(0,-1){0.08}}
 \put(-2,0){\line(0,-1){0.08}}
 \put(-1,0){\line(0,-1){0.08}}
 \put(1,0){\line(0,-1){0.08}}
 \put(2,0){\line(0,-1){0.08}}
 \put(3,0){\line(0,-1){0.08}}
 \put(-3,-0.22){\makebox(0,0){$-3$}}
 \put(-2,-0.22){\makebox(0,0){$-2$}}
 \put(-1,-0.22){\makebox(0,0){$-1$}}
 \put(0,-0.22){\makebox(0,0){$0$}}
 \put(1,-0.22){\makebox(0,0){$1$}}
 \put(2,-0.22){\makebox(0,0){$2$}}
 \put(3,-0.22){\makebox(0,0){$3$}}
 \thicklines
 \put(-3.85,0){\line(1,0){0.85}}
 \put(-3,0){\line(1,2){1}}
 \put(-2,2){\line(1,-2){1}}
 \put(-1,0){\line(1,0){2}}
 \put(1,0){\line(1,2){1}}
 \put(2,2){\line(1,-2){1}}
 \put(3,0){\line(1,0){0.85}}
\end{picture}
\par\smallskip
{\small The hat function \(\psi(s)=(1-\lvert |s|-2\rvert)_+\).}%
}
\end{minipage}
\end{center}

We construct the approximation in successive stages, indexed by the
nonnegative integer \(l=0,1,2,\ldots\). At stage \(l\), use the finite
family and weights constructed in Lemma~\ref{lem:odd-rounding} for the
matrix \(16^lG\), with parameter \(P=L16^{2l}\). Multiply each vector
in that family by \(8^{-l}\), keeping its weight unchanged. Denote the
resulting family by \(\mathcal C_l\) and its weight function by \(d_l\).
For each \(l\), these choices are fixed once and for all.

At this stage we also discard small coordinates. For an arbitrary vector
\(Y=(Y(1),\ldots,Y(M))\in\R^M\), define \(T_l(Y)\in\R^M\) by
\[
 (T_l(Y))(i):=
 \begin{cases}
  Y(i),& |Y(i)|>4\cdot8^{-l},\\
  0,& |Y(i)|\le4\cdot8^{-l},
 \end{cases}
 \qquad  \text{for $ i\in[M]$}.
\]
Thus \(T_l\) keeps the coordinates whose magnitudes exceed \(4\cdot8^{-l}\)
and sets the others to zero. We also apply \(\psi\) to vectors coordinatewise.

We now describe how to combine these vectors. We record a construction
as a pair \((Y,w)\), where \(Y\in\R^M\setminus\{0\}\) is the resulting
vector and the positive integer \(w\) is its construction cost.
For each integer \(q\ge1\), the family \(\mathcal Y_l^{(q)}\) records the vectors
and costs obtainable using at most \(q\) successive levels, starting
at level \(l\). Thus the available levels are
\(l,l+1,\ldots,l+q-1\). We start with
\(\mathcal Y_l^{(0)}=\varnothing\) for every \(l\ge0\).

Suppose the families for \(q\) levels have been defined. To construct
an output in \(\mathcal Y_l^{(q+1)}\), choose finite subfamilies
\[
 \mathcal A\subset\mathcal C_l,\qquad
 \mathcal B\subset\mathcal Y_{l+1}^{(q)}.
\]
The first group supplies vectors from \(\mathcal C_l\). Each pair
\((Y',w')\in\mathcal B\) supplies a vector already constructed at level
\(l+1\), together with its recorded cost.

Within each group, require the vector supports to be pairwise disjoint.
Join an input from \(\mathcal A\) to an input from \(\mathcal B\) whenever
their supports intersect. We combine one connected group at a time,
so require this bipartite graph to be nonempty and connected.
A single input is allowed. The two groups are distinct vertex sets,
even if a vector occurs in both.

Let \(m\) be the number of selected inputs and \(s\) the sum of their
support sizes:
\[
 m:=|\mathcal A|+|\mathcal B|,\qquad
 s:=\sum_{V\in\mathcal A}|\supp V|
       +\sum_{(Y',w')\in\mathcal B}|\supp Y'|.
\]
A coordinate belonging to vectors in both groups is counted twice
in \(s\). First add the selected vectors and discard small coordinates:
\[
 Y:=T_l\left(\sum_{V\in\mathcal A}V
                  +\sum_{(Y',w')\in\mathcal B}Y'\right).
\]
If \(Y=0\), discard this output. Otherwise assign it the cost
\[
 w:=5\sum_{V\in\mathcal A}d_l(V)
       +\sum_{(Y',w')\in\mathcal B}w'
       +\left\lceil16m\log_2(2+s/m)\right\rceil.
\]
The three terms account for selecting the vectors from \(\mathcal C_l\),
the recorded costs of the vectors from the next level, and the cost of
combining all the inputs. The factors \(5\) and \(16\) are justified
by the counting argument below.

Let \(\mathcal Y_l^{(q+1)}\) consist of all pairs \((Y,w)\) obtained
in this way. When \(q=0\), the second group is empty, so connectivity
forces \(\mathcal A\) to contain a single vector. Thus
\(\mathcal Y_l^{(1)}\) is obtained by truncating individual vectors
from \(\mathcal C_l\) and assigning their costs by the same formula.
Different constructions of the same vector may have different costs.

Allow any finite number of levels by putting
\(\mathcal Y_l:=\bigcup_{q\ge1}\mathcal Y_l^{(q)}\). For \(u>0\),
apply \(\psi(u\,\cdot)\) to each vector constructed at level zero
and discard zero outputs. For each resulting vector \(W\), take
the smallest cost among all constructions producing it. Precisely,
\begin{equation}\label{e:Wu-definition}
 \begin{aligned}
 \mathcal W_u
   &:=\{\psi(uY):(Y,w)\in\mathcal Y_0\}\setminus\{0\},\\
 d(W)&:=\min\{w:(Y,w)\in\mathcal Y_0,\ \psi(uY)=W\}.
 \end{aligned}
\end{equation}
For each fixed \(l\), the families \(\mathcal Y_l^{(q)}\) are finite
and increase with \(q\); hence \(\mathcal W_u\) is countable.
Every \(W\in\mathcal W_u\) has at least one construction with a positive
integer cost, so the minimum exists. The family and its weights depend
only on the fixed matrix families and \(u\), independently of \(p,x,b\).

\begin{lemma}[Local approximation of the tent function]\label{lem:tent-approx}
Let \(L^{-1/2}\le u\le u_0:=1/32\). The weighted family
\((\mathcal W_u,d)\) satisfies \eqref{e:count-weight} with \(r=M\).
For each \(p\in[p_0,2)\) and \(x\in\R^N\) with
\(\sum_{i=1}^M|t_i|^p=L\), there exist finite subfamilies
\(\mathcal W_{b,u}\subset\mathcal W_u\) with pairwise disjoint supports,
chosen measurably in \(b>0\). Their sums
\(A_{b,u}:=\sum_{W\in\mathcal W_{b,u}}W\) satisfy
\begin{equation}\label{e:approxcode}
 \int_0^\infty|\mathcal W_{b,u}|\,b^{p-1}\,db\le CB,\qquad
 \int_0^\infty\sum_{W\in\mathcal W_{b,u}}d(W)\,b^{p-1}\,db
       \le CB\log(2L),
\end{equation}
and
\begin{equation}\label{e:approxe}
 \begin{aligned}
 \int_0^\infty|\supp F_b\cup\supp A_{b,u}|\,b^{p-1}\,db&\le CL,\\
 \int_0^\infty\|F_b-A_{b,u}\|_2^2\,b^{p-1}\,db&\le CLu^2.
 \end{aligned}
\end{equation}
Here \(B=u^{-p}\kappa_p\) and \(C=C(p_0)\).
\end{lemma}

\begin{proof}
We first verify that the construction costs defining \(d(W)\) give the
counting condition. We then apply Lemma~\ref{lem:odd-rounding} at
successive scales and combine its outputs to obtain
\(\mathcal W_{b,u}\). The last two steps estimate the number and weights
of these vectors, and then their supports and approximation error.
Throughout the proof, \(C\) depends at most on \(p_0\).

\medskip\noindent\emph{Step 1. Counting vectors and estimating the cost of combining them.}
Give each choice among \(q\ge1\) options the integer cost
\(1+\lceil\log_2q\rceil\). The available options must depend only on
the fixed data and the preceding choices. For a fixed starting
coordinate, these choices form a rooted tree: the root represents
the start of the construction, and each branch records one available
choice. A path from the root records a finite sequence of choices.
If \(w(\pi)\) is its total cost and \(|\pi|\) is its number of steps,
then \(q2^{-(1+\lceil\log_2q\rceil)}\le1/2\) implies, by induction,
\[
 \sum_{\pi:\,|\pi|=j}2^{-w(\pi)}\le2^{-j},\qquad
 \sum_\pi2^{-w(\pi)}\le\sum_{j\ge0}2^{-j}=2.
\]
The second sum includes all finite paths, whether the construction
has finished or not. In particular,
\[
 {\bigl|\{\pi:w(\pi)\le\ell\}\bigr|}
 \le2^\ell\sum_\pi2^{-w(\pi)}\le2^{\ell+1}.
\]
Thus it suffices to show that every output can be constructed from
any coordinate in its support at a cost no larger than its assigned
weight.

First consider a vector \(V\) in a family satisfying
\eqref{e:count-weight}, and fix \(i\in\supp V\). Choose the integer
\(d(V)\) by starting at \(1\) and repeatedly deciding whether to stop
or increase the integer. These \(d(V)\) two-way choices cost
\(2d(V)\). Next choose \(V\) among the vectors containing \(i\) with
weight at most \(d(V)\). There are at most \(2^{d(V)+1}\) such vectors,
so the second choice costs at most \(d(V)+2\). The total cost is
\[
 2d(V)+d(V)+2\le5d(V).
\]
This applies in particular to every fixed family
\((\mathcal C_l,d_l)\).

Now consider a connected graph in the definition of
\(\mathcal Y_l^{(q+1)}\), with \(m\) input vectors and total support
size \(s\). Starting from a coordinate in the support of the output,
choose one of the two input families and construct an input vector
containing that coordinate. Regard this vector as the root. Process
the selected vectors in the order in which they were selected.
When the current vector has \(a\) support coordinates and \(e\)
neighbors not yet selected, choose one intersection coordinate for
each of these neighbors. The \(e\) coordinates are distinct, because
vectors in the opposite family have disjoint supports. Choose
\(e\) by successive stop-or-continue decisions, choose the
\(e\)-element subset of the ordered support, and construct the
neighbors from these coordinates in increasing order.

The edges used to select new neighbors form a rooted spanning tree
of the component; any other edges are determined by the vector
supports. Stop after every selected vector has been processed.
Every input is then constructed exactly once. Choices producing
repeated vertices or intersecting supports within one family are
discarded. Allowing choices from the fixed families in this way
includes every component used in the definition of \(\mathcal Y_l\).

The initial choice of family costs \(2\). At a vertex the additional
cost, excluding the construction of its neighbors, is at most
\[
 2(e+1)+1+\left\lceil\log_2\binom ae\right\rceil
 \le2e+4+2e\log_2(2+a/e).
\]
Here the term containing \(e\) is zero when \(e=0\); for \(e\ge1\),
use \(\binom ae\le(3a/e)^e\). Write \(a_v,e_v\) for these quantities
at vertex \(v\). There are \(m-1\) edges in the spanning tree, so
\(E:=\sum_ve_v=m-1\), while \(\sum_va_v=s\). Concavity of the
logarithm gives, for \(E>0\),
\[
 \sum_{v:e_v>0}e_v\log_2(2+a_v/e_v)
 \le E\log_2(2+s/E)\le m\log_2(2+s/m).
\]
The sum is zero if \(m=1\). Since \(s\ge m\ge1\), the total cost
of specifying how the inputs are combined is at most
\[
 2+6m+2m\log_2(2+s/m)\le16m\log_2(2+s/m).
\]
Construct an input \(V\in\mathcal C_l\) at cost at most \(5d_l(V)\),
and an input from \(\mathcal Y_{l+1}^{(q)}\) recursively at its
recorded cost. The level is determined by the recursion and needs
no additional choice. Induction on the finite number of levels now
shows that every pair \((Y,w)\in\mathcal Y_l\) can be constructed
from any coordinate in \(\supp Y\) at cost at most \(w\).
Applying \(\psi(u\,\cdot)\) adds no choices and only reduces the
support. Taking the minimum in \eqref{e:Wu-definition} therefore
proves \eqref{e:count-weight} for \((\mathcal W_u,d)\).

We also record the estimate for combining several components.
If their input counts and support sizes are \(m_\gamma,s_\gamma\),
put \(m=\sum_\gamma m_\gamma\) and \(s=\sum_\gamma s_\gamma\).
Concavity gives
\[
 \sum_\gamma m_\gamma\log(2+s_\gamma/m_\gamma)
 \le m\log(2+s/m).
\]
Thus the total added cost is at most \(Cm\log(2+s/m)\), including
the ceilings, which add at most \(m\). The same construction works
when the two input families enter with prescribed opposite signs,
and when a fixed coordinatewise function vanishing at zero is applied
to each component sum. For the resulting family, the maximum over
starting coordinates of the least positive construction cost gives
a weight satisfying \eqref{e:count-weight}. We will use this
observation again in Subsection~\ref{sec-3-3}.

For later integration, set
\[
 N_*:=\int_0^\infty m(b)b^{p-1}\,db,\qquad
 H_*:=\int_0^\infty s(b)b^{p-1}\,db.
\]
When \(0<N_*<\infty\) and \(H_*<\infty\), Jensen's inequality with
probability density \(m(b)b^{p-1}/N_*\) yields
\begin{equation}\label{e:merge-cost}
 \int_0^\infty m(b)\log\left(2+\frac{s(b)}{m(b)}\right)b^{p-1}\,db
 \le N_*\log(2+H_*/N_*).
\end{equation}
The integrand is zero where \(m(b)=0\), and both sides are zero if
\(N_*=0\). The right-hand side is increasing in both \(N_*\) and
\(H_*\), so upper bounds for these quantities may be substituted.

\medskip\noindent\emph{Step 2. Obtaining a decomposition by successive roundings.}
Fix \(p,x,u\) as in the statement. Retain
\(\alpha=\min\{p_0/2,1/2\}>0\) from Subsection~\ref{sec:quant}.
For each \(b>0\), put \(h=ub\) and start with \(n_0=n_h\).
The substitution \(h=ub\) in \eqref{e:cost} and \eqref{e:counts}
gives the two estimates used below:
\begin{align*}
 \int_0^\infty\|n_{ub}\|_\alpha^\alpha b^{p-1}\,db&\le CB,\\
 \int_0^\infty{\bigl|\{i\in[M]:\max(|t_i|,|R_{ub}(i)|)>vub\}\bigr|}
                   b^{p-1}\,db
 &\le CLBv^{-2}\log(2/v)\qquad(0<v\le1/2).
\end{align*}
We will also use
\begin{equation}\label{e:budget}
 \frac12\le B\le CL.
\end{equation}
Indeed, \(L\ge2\) and \(p_0\le p<2\) imply
\[
 \frac12=\int_1^2s^{-2}\,ds\le\kappa_p
 \le L^{1-p/2}\int_1^\infty s^{-p/2-1}\,ds
 \le\frac{2}{p_0}L^{1-p/2},
\]
and \(1\le u^{-p}\le L^{p/2}\).

Apply Lemma~\ref{lem:odd-rounding} to \(16^lG\) and \(n_l\),
and call the resulting rounding \(n_{l+1}\). This application is
valid with \(P=L16^{2l}\), since \(G\) is symmetric and
\(\sum_jG_{ij}^2\le L\). The degree bound \(D_l\) in the fixed
construction of \(\mathcal C_l\) satisfies
\begin{equation}\label{e:degree}
 D_l\le CL^2 16^{4l},\qquad
 \log(2+D_l)\le C\bigl(\log(2L)+l\bigr).
\end{equation}
Let \(k_l\) be the number of odd coordinates of \(n_l\). The
decrease in the integer cost in \eqref{e:step} gives
\begin{equation}\label{e:tailnumber}
 k_l\le\|n_l\|_\alpha^\alpha
       \le2^{-\alpha l}\|n_h\|_\alpha^\alpha,\qquad
 \int_0^\infty k_l b^{p-1}\,db\le C2^{-\alpha l}B.
\end{equation}
Every nonzero integer vector has cost at least one, so \(n_l=0\)
for all sufficiently large \(l\), for each fixed \(b\). At every
rounding choose the first admissible sign vector in a prescribed
order. This makes all outputs functions of the integer input and
the fixed matrices.

Multiply the remaining outputs of Lemma~\ref{lem:odd-rounding} by
\(8^{-l}\), and denote them by \(c_l,e_l,z_l\). Since
\(8^{-l}16^l=2^l\), the rounding identity becomes
\[
 2^lGn_l=2^{l+1}Gn_{l+1}+c_l+e_l+z_l,\qquad
 \|e_l\|_\infty\le8^{-l},\qquad
 \|z_l\|_2\le C\,8^{-l}\sqrt{k_l}.
\]
Here \(c_l=\sum_{\nu=1}^{q_l}c_{l,\nu}\), where the vectors
\(c_{l,\nu}\in\mathcal C_l\) have pairwise disjoint supports and
\[
 q_l\le k_l,\qquad
 \sum_{\nu=1}^{q_l}|\supp c_{l,\nu}|\le D_lk_l,\qquad
 \sum_{\nu=1}^{q_l}d_l(c_{l,\nu})
       \le Ck_l\bigl(\log(2L)+l\bigr).
\]
Set all outputs to zero once \(n_l=0\). Telescoping the identities
and using \eqref{e:tailnumber}, we obtain
\begin{equation}\label{e:identity}
 \begin{aligned}
 2^lGn_l&=\sum_{j\ge l}(c_j+e_j+z_j),\\
 \sum_{j\ge l}\|z_j\|_2
 &\le C\bigl(\|n_h\|_\alpha^\alpha\bigr)^{1/2}
       \sum_{j\ge l}8^{-j}2^{-\alpha j/2}\\
 &\le C\,8^{-l}2^{-\alpha l/2}
          \bigl(\|n_h\|_\alpha^\alpha\bigr)^{1/2}.
 \end{aligned}
\end{equation}
These sums are finite for each \(b\).

We need one further estimate for the rounding up to level \(l\).
Rounding preserves zero coordinates, and each entry of
\(n_j-2n_{j+1}\) has modulus at most one. Hence
\[
 n_h-2^ln_l=\sum_{j<l}2^j(n_j-2n_{j+1}),\qquad
 \|n_h-2^ln_l\|_2^2
 \le4^l|\supp n_h|\le4^l\|n_h\|_\alpha^\alpha.
\]
Since \(\|G\|_{\op}=L\), this implies
\begin{equation}\label{e:partial}
 \|G(n_h-2^ln_l)\|_2^2\le L^24^l\|n_h\|_\alpha^\alpha.
\end{equation}

\medskip\noindent\emph{Step 3. Constructing the subfamilies and estimating their weights.}
We now combine the vectors \(c_{l,\nu}\), starting at the last
nonzero level and proceeding toward level zero. Begin with an empty
family above that level. Given a family \(\mathcal V_{l+1}\) with
pairwise disjoint supports, form its bipartite overlap graph with
\(\{c_{l,\nu}:1\le\nu\le q_l\}\). For each connected component,
add its vectors, apply \(T_l\), and discard the output if it is
zero. Let \(\mathcal V_l\) be the remaining family, and set
\(y_l:=\sum_{Y\in\mathcal V_l}Y\).

Distinct components have disjoint support unions, so the vectors
in \(\mathcal V_l\) again have pairwise disjoint supports. Since
\(T_l\) acts coordinatewise and vanishes at zero,
\[
 g_l:=y_{l+1}+c_l,\qquad y_l=T_l(g_l),\qquad
 \|y_l-g_l\|_\infty\le4\cdot8^{-l}.
\]
Assign each output the cost in the definition of \(\mathcal Y_l\).
This is precisely the recursive construction defining that family,
so every resulting pair belongs to \(\mathcal Y_l\). Each input
is used in at most one output, and no input is split.

Apply \(\psi(u\,\cdot)\) to the vectors in \(\mathcal V_0\) and
discard zero outputs. This defines \(\mathcal W_{b,u}\subset
\mathcal W_u\), whose supports are pairwise disjoint. In particular,
\[
 A_{b,u}=\sum_{W\in\mathcal W_{b,u}}W=\psi(uy_0).
\]
Every output component uses at least one input. Backward induction
therefore gives
\[
 |\mathcal V_l|\le|\mathcal V_{l+1}|+q_l
       \le\sum_{j\ge l}q_j\le\sum_{j\ge l}k_j.
\]
It follows from \eqref{e:tailnumber} that
\[
 \int_0^\infty|\mathcal W_{b,u}|b^{p-1}\,db
 \le\sum_{l\ge0}\int_0^\infty k_l b^{p-1}\,db
 \le CB\sum_{l\ge0}2^{-\alpha l}\le CB.
\]
This proves the first estimate in \eqref{e:approxcode}.

To estimate the weights, we also need the support sizes entering
each combination. Put
\[
 Z_l:=\sum_{j\ge l}z_j,\qquad X_l:=2^lGn_l-Z_l.
\]
Thus \(X_l\) is the tail of the rounded decomposition with the
\(z_j\)-errors removed. The identities in Step~2 give
\[
 X_l=X_{l+1}+c_l+e_l,\qquad
 g_l-X_l=(y_{l+1}-X_{l+1})-e_l.
\]
Iterating from the terminating level, and accounting for the
truncations at levels above \(l\), yields
\[
 \|g_l-X_l\|_\infty
 \le\sum_{j\ge l}8^{-j}+4\sum_{j>l}8^{-j}
 =\frac{12}{7}\,8^{-l}.
\]
If \(i\in\supp y_l\), then \(|g_l(i)|>4\cdot8^{-l}\), and hence
\(|X_l(i)|>(4-12/7)8^{-l}>2\cdot8^{-l}\).
On the other hand, \(t-R_h=hGn_h\), so
\[
 X_l=\frac{t-R_h}{h}-G(n_h-2^ln_l)-Z_l.
\]
If \(|t_i|,|R_h(i)|\le8^{-l}h/3\),
\(|G(n_h-2^ln_l)(i)|\le8^{-l}/3\), and
\(|Z_l(i)|\le8^{-l}\), this identity gives
\(|X_l(i)|\le2\cdot8^{-l}\). Thus at least one of these bounds
must fail on \(\supp y_l\). Counting the corresponding coordinates
gives
\begin{align*}
 |\supp y_l|
 &\le{\bigl|\{i\in[M]:\max(|t_i|,|R_h(i)|)>8^{-l}h/3\}\bigr|}\\
 &\quad+9\cdot8^{2l}\|G(n_h-2^ln_l)\|_2^2
             +8^{2l}\|Z_l\|_2^2.
\end{align*}
Apply the residual-count estimate in Step~2 with \(v=8^{-l}/3\),
and use \eqref{e:partial} and \eqref{e:identity} for the last two
terms. After integration,
\[
 \int_0^\infty|\supp y_l|b^{p-1}\,db
 \le CB\left[L\,8^{2l}\log(6\cdot8^l)
             +L^2\,4^l\,8^{2l}+1\right].
\]

At level \(l\), let \(m_l(b)\) be the number of input vectors and
\(s_l(b)\) the sum of their support sizes. The disjointness within
each input family and the preceding count give
\[
 m_l(b)=|\mathcal V_{l+1}|+q_l\le\sum_{j\ge l}k_j,\qquad
 s_l(b)\le|\supp y_{l+1}|+D_lk_l.
\]
Together with \eqref{e:degree} and \eqref{e:tailnumber}, the support
estimate implies, for an absolute \(C_1>1\),
\[
 N_l:=\int_0^\infty m_l(b)b^{p-1}\,db\le CB2^{-\alpha l},\qquad
 H_l:=\int_0^\infty s_l(b)b^{p-1}\,db\le CBL^2C_1^{l+1}.
\]
The exponential growth of the support bound causes no difficulty:
support sizes enter the combination cost only through a logarithm.

Expanding the recorded costs through the recursion counts each input
at most once. Since \(d(W)\) is no larger than the cost of the
chosen construction, Step~1 gives
\[
 \sum_{W\in\mathcal W_{b,u}}d(W)
 \le5\sum_{l\ge0}\sum_{\nu=1}^{q_l}d_l(c_{l,\nu})
      +C\sum_{l\ge0}m_l(b)\log\left(2+\frac{s_l(b)}{m_l(b)}\right).
\]
As before, a summand with \(m_l(b)=0\) is zero. The first term has
integral at most
\[
 5\int_0^\infty\sum_{l\ge0}\sum_{\nu=1}^{q_l}
                 d_l(c_{l,\nu})b^{p-1}\,db
 \le CB\sum_{l\ge0}2^{-\alpha l}\bigl(\log(2L)+l\bigr)
 \le CB\log(2L).
\]
For the second term, \eqref{e:merge-cost} gives
\begin{align*}
 C\sum_{l\ge0}N_l\log(2+H_l/N_l)
 &\le CB\sum_{l\ge0}2^{-\alpha l}
                  \bigl(\log(2L)+l+1\bigr)\\
 &\le CB\log(2L).
\end{align*}
Terms with \(N_l=0\) are zero. Both series converge with constants
depending only on \(\alpha\), hence only on \(p_0\). This proves
the second estimate in \eqref{e:approxcode}.

\medskip\noindent\emph{Step 4. Estimating the supports and approximation error.}
Recall that \(F_b=\psi(t/b)\) and \(A_{b,u}=\psi(uy_0)\).
The estimates at level zero, together with
\(\|R_h\|_\infty\le3h/2\), give
\[
 |t_i/b-uy_0(i)|
 \le u\left(\frac32+\frac{12}{7}+4+|Z_0(i)|\right)
 \le u\bigl(8+|Z_0(i)|\bigr).
\]
Moreover, \eqref{e:identity} and the first estimate in Step~2 imply
\[
 \int_0^\infty\|Z_0\|_2^2b^{p-1}\,db\le CB.
\]
To use these bounds, separate the coordinates according to whether
\(|t_i|>b/2\). Put \(T_b:=\{i\in[M]:|t_i|>b/2\}\). Then
\[
 \int_0^\infty|T_b|b^{p-1}\,db
 =\sum_{i=1}^M\int_0^{2|t_i|}b^{p-1}\,db
 =\frac{2^p}{p}\sum_{i=1}^M|t_i|^p\le CL.
\]
On \(T_b\), the \(1\)-Lipschitz property of \(\psi\) yields
\[
 |F_b(i)-A_{b,u}(i)|\le u\bigl(8+|Z_0(i)|\bigr).
\]
Outside \(T_b\), we have \(F_b(i)=0\). If \(A_{b,u}(i)\ne0\),
then \(|uy_0(i)|>1\). Since \(8u\le1/4\),
\[
 u|Z_0(i)|\ge|uy_0(i)|-|t_i|/b-8u>1/4.
\]
Consequently,
\[
 {\bigl|\{i\notin T_b:A_{b,u}(i)\ne0\}\bigr|}
 \le16u^2\|Z_0\|_2^2.
\]
The functions \(F_b\) and \(A_{b,u}\) take values in \([0,1]\),
and \(\supp F_b\subset T_b\). Combining the two sets of
coordinates therefore gives
\begin{align*}
 |\supp F_b\cup\supp A_{b,u}|
   &\le|T_b|+16u^2\|Z_0\|_2^2,\\
 \|F_b-A_{b,u}\|_2^2
   &\le128u^2|T_b|+18u^2\|Z_0\|_2^2.
\end{align*}
Integrating and using \(B\le CL\) from \eqref{e:budget} proves
both estimates in \eqref{e:approxe}.

Finally, every choice in the construction was fixed as a function
of the integer input. The subfamily \(\mathcal W_{b,u}\) therefore
depends on \(b\) only through \(n_{ub}\), which is a countably
valued Borel function by Subsection~\ref{sec:quant}. Hence
\(b\mapsto\1_{\{W\in\mathcal W_{b,u}\}}\) is measurable for every
\(W\in\mathcal W_u\), as are the counts and weighted sums used
above. Tonelli's theorem justifies all interchanges of nonnegative
sums and integrals.
\end{proof}

\subsection{Paired signing and uniform moment estimates}\label{sec-3-3}

\begin{lemma}[Paired signing]\label{lem:sign}
{
Let \(\mathcal W\subset\R^M\setminus\{0\}\), let \(L\ge2\), and
suppose each \(W\in\mathcal W\) is assigned a positive integer
\(d(W)\) such that
\[
 {\bigl|\{W\in\mathcal W:i\in\supp W,\ d(W)\le\ell\}\bigr|}\le2^{\ell+1}
 \quad\text{for every }i\in[M]\text{ and integer }\ell\ge1.
\]
Then there are signs \(\eta_i\) opposite on each prescribed pair with
}
\begin{equation}\label{e:lll}
 \left|\sum_i\eta_i W_i\right|
 \le C\norm W_2
 \left(\sqrt{d(W)+\log(2L)}+\sqrt{|\supp W|/L}\right)
 \quad{\text{for every }W\in\mathcal W}.
\end{equation}
\end{lemma}
\begin{proof}
First suppose that \(\mathcal W\) is finite. Write the prescribed
pairs as \(J_j=\{i_j,i'_j\}\), \(1\le j\le r=M/2\). Choose
independent random signs \(\sigma_1,\ldots,\sigma_r\), each taking
the values \(\pm1\) with probability \(1/2\), and set
\[
 \eta_{i_j}=\sigma_j,\qquad \eta_{i'_j}=-\sigma_j.
\]
These signs are opposite on each pair. For \(W\in\mathcal W\), put
\[
 S_W:=\sum_{i=1}^M\eta_iW_i
     =\sum_{j=1}^r\sigma_j(W_{i_j}-W_{i'_j}).
\]
We first estimate the probability that \(S_W\) is large. Since
\[
 \sum_{j=1}^r(W_{i_j}-W_{i'_j})^2
 \le2\sum_{j=1}^r(W_{i_j}^2+W_{i'_j}^2)=2\|W\|_2^2,
\]
independence and \(\cosh t\le e^{t^2/2}\) give, for \(\theta\in\R\),
\[
 \E e^{\theta S_W}
 =\prod_{j=1}^r\cosh\bigl(\theta(W_{i_j}-W_{i'_j})\bigr)
 \le\exp\bigl(\theta^2\|W\|_2^2\bigr).
\]
For \(z>0\), exponential Markov's inequality with
\(\theta=z/(2\|W\|_2)\) therefore yields
\[
 \Prob\{S_W>z\|W\|_2\}
 \le\exp\bigl(-\theta z\|W\|_2+\theta^2\|W\|_2^2\bigr)
 =e^{-z^2/4}.
\]
Applying the same argument to \(-S_W\) gives
\[
 \Prob\{|S_W|>z\|W\|_2\}\le2e^{-z^2/4}.
\]

We now show that the required bounds can hold simultaneously.
For each \(W\in\mathcal W\), define
\[
 s_W:=|\supp W|,\qquad
 z_W:=8\left(\sqrt{d(W)+\log(2L)}+\sqrt{s_W/L}\right),
\]
and let \(E_W:=\{|S_W|>z_W\|W\|_2\}\) be the event that the
desired bound fails. Assign it the number
\[
 a_W:=\frac{2^{-2d(W)}}{16L}.
\]
The counting hypothesis bounds the total of these numbers at each
coordinate:
\[
 \sum_{W:\,i\in\supp W}a_W
 \le\frac1{16L}\sum_{\ell\ge1}2^{\ell+1}2^{-2\ell}
 =\frac1{8L},\qquad i\in[M].
\]

Join distinct vectors \(U,W\) by an edge, written \(U\sim W\),
if their supports intersect a common pair \(J_j\). The event
\(E_W\) is determined by the signs \(\sigma_j\) for pairs meeting
\(\supp W\). Every nonneighbor uses only signs outside this set,
so \(E_W\) is independent of the whole collection of events
indexed by its nonneighbors. This is a dependency graph for the
events \(E_W\).

At most \(s_W\) pairs meet \(\supp W\), and each pair contains
two coordinates. The coordinate estimate above thus gives
\[
 \sum_{U\sim W}a_U\le\frac{2s_W}{8L}=\frac{s_W}{4L}.
\]
Since \(0<a_U\le1/2\), we have \(\log(1-a_U)\ge-2a_U\), and hence
\[
 \prod_{U\sim W}(1-a_U)
 =\exp\left(\sum_{U\sim W}\log(1-a_U)\right)
 \ge\exp\left(-2\sum_{U\sim W}a_U\right)
 \ge\exp\left(-\frac{s_W}{2L}\right).
\]
On the other hand, the probability estimate for \(S_W\) and
\((\sqrt a+\sqrt b)^2\ge a+b\) imply
\begin{align*}
 \Prob(E_W)
 &\le2e^{-z_W^2/4}\\
 &\le2\exp\left[-16\left(d(W)+\log(2L)+s_W/L\right)\right]\\
 &\le\frac{2^{-2d(W)}}{16L}\exp\left(-\frac{s_W}{2L}\right)\\
 &\le a_W\prod_{U\sim W}(1-a_U),
\end{align*}
where the third inequality uses \(d(W)\ge1\) and \(L\ge2\).
This is the hypothesis of the asymmetric Lov\'asz local lemma
\cite[Lemma~5.1.1]{AS}. It follows that
\[
 \Prob\left(\bigcap_{W\in\mathcal W}E_W^c\right)
 \ge\prod_{W\in\mathcal W}(1-a_W)>0.
\]
Thus some paired signing satisfies \eqref{e:lll} for every vector
in the finite family, with \(C=8\).

Finally, let \(\mathcal W\) be arbitrary. There are only \(2^r\)
paired signings. If none worked for all of \(\mathcal W\), choose
for each signing one vector on which \eqref{e:lll} fails with
\(C=8\). These vectors form a finite subfamily for which no paired
signing works, contradicting the finite case. Hence one signing
satisfies \eqref{e:lll} simultaneously for all \(W\in\mathcal W\).
\end{proof}

{
The counting hypothesis makes \(\mathcal W\) countable: it is the
union, over \(i\in[M]\) and integers \(\ell\ge1\), of the finite sets
in that hypothesis. The conclusion concerns one of the finitely
many paired signings and holds simultaneously for all vectors in
\(\mathcal W\).
}

\begin{proof}[Completion of the proof of Theorem~\ref{thm:below-sign}]
We first assume \(L\ge u_0^{-2}\), where \(u_0=1/32\).
For \(p\in[p_0,2)\), call \((p,x)\) normalized if
\[
 t=V^{\mathsf T}x,\qquad \sum_{i=1}^M|t_i|^p=L.
\]
We will find one paired signing that works for every normalized
pair. To do so, we compare the approximations from
Lemma~\ref{lem:tent-approx} at successive accuracies and apply
Lemma~\ref{lem:sign} to a common family containing all their
differences. We then integrate the tent functions to recover the
\(p\)-th moments.

\medskip\noindent\emph{Step 1. A common family of approximation differences.}
Set
\[
 Q=\lfloor\log_2(u_0\sqrt L)\rfloor,\qquad
 u_q=u_0 2^{-q}\quad(0\le q\le Q).
\]
Then \(L^{-1/2}\le u_Q<2L^{-1/2}\), every \(u_q\) is admissible
in Lemma~\ref{lem:tent-approx}, and \(Q+1\le C\log(2L)\).
Fix the families \(\mathcal W_{u_q}\) from that lemma, with weights
\(d_q(W)\). These choices depend on the frame and the accuracies
\(u_q\), independently of \(p,x,b\).

For each normalized \((p,x)\) and \(b>0\), take the subfamilies
\(\mathcal W_{b,u_q}\) supplied by Lemma~\ref{lem:tent-approx}.
Write
\[
 A_q=A_{b,u_q},\qquad A_{-1}=0,\qquad
 U_q=A_q-A_{q-1},\qquad B_q=u_q^{-p}\kappa_p.
\]
We suppress the dependence of these vectors on \(p,x,b\).
The differences telescope: \(A_Q=\sum_{q=0}^QU_q\).
Also, the disjoint supports and the values in \([0,1]\) give
\[
 0\le A_q(i)\le1,\qquad
 \sum_{W\in\mathcal W_{b,u_q}}|\supp W|=|\supp A_q|.
\]

For \(q\ge1\), form the bipartite graph of
\(\mathcal W_{b,u_q}\) and \(\mathcal W_{b,u_{q-1}}\), joining
two vectors when their supports intersect. Treat the two families
as distinct vertex sets. On each connected component, subtract the
sum from the second family from the sum from the first, and discard
zero outputs. Denote the resulting family by \(\mathcal U_{b,q}\);
for \(q=0\), put \(\mathcal U_{b,0}=\mathcal W_{b,u_0}\).
Distinct components have disjoint support unions, so
\[
 U_q=\sum_{W\in\mathcal U_{b,q}}W,\qquad
 \supp W\cap\supp W'=\varnothing
 \quad(W,W'\in\mathcal U_{b,q},\ W\ne W').
\]

Let \(\mathcal U\) be the union of these families over all
normalized \((p,x)\), all \(b>0\), and all \(0\le q\le Q\).
This one family contains every vector to which we will apply
Lemma~\ref{lem:sign}. We assign its weights by the counting
construction in Step~1 of the proof of Lemma~\ref{lem:tent-approx}.
First choose \(q\), at cost \(1+\lceil\log_2(Q+1)\rceil\).
For \(q=0\), select one input vector at cost at most \(5d_0(W)\).
For \(q\ge1\), use the construction for combining two families
with prescribed opposite signs; each input \(W\) from level \(q\)
or \(q-1\) costs at most \(5d_q(W)\) or \(5d_{q-1}(W)\),
respectively.

All choices in these constructions are from fixed families; no
choice of \(p,x,b\) is needed. For each output \(W\), take the
maximum, over coordinates in \(\supp W\), of the least
construction cost starting from that coordinate. The counting
argument of Lemma~\ref{lem:tent-approx} gives positive integer
weights \(d(W)\) satisfying \eqref{e:count-weight} for \(r=M\).

\medskip\noindent\emph{Step 2. Choosing one signing and estimating the differences.}
Apply Lemma~\ref{lem:sign} once to \((\mathcal U,d)\), and fix
the resulting paired signs \(\eta_i\). Since \(\mathcal U\)
contains all the families just constructed, the same signs work
for every normalized \((p,x)\), every \(b>0\), and every \(q\).
We now estimate their discrepancy for a fixed normalized pair.

For each \(q\), Lemma~\ref{lem:tent-approx} bounds the integrated
number of input vectors by \(CB_q\), their total weight by
\(CB_q\log(2L)\), and their total support size by \(CL\).
For \(q\ge1\), these bounds include both input families, since
\(B_{q-1}\le B_q\). By \eqref{e:merge-cost}, combining the
components adds integrated weight at most
\[
 CB_q\log(2+CL/B_q)\le CB_q\log(2L),
\]
where we used \(B_q\ge1/2\) from \eqref{e:budget}.
Choosing \(q\) adds at most \(CB_q\log(2+Q)\), which is
absorbed in the same bound. Each output uses at least one input,
and its support lies in the union of the input supports. Thus
the integrated output count is at most \(CB_q\), and the
integrated sum of output support sizes is at most \(CL\).

For the squared norms, if \(q\ge1\), then
\(U_q=(A_q-F_b)-(A_{q-1}-F_b)\). Hence \eqref{e:approxe} gives
\begin{align*}
 \int_0^\infty\|U_q\|_2^2 b^{p-1}\,db
 &\le2\int_0^\infty\|A_q-F_b\|_2^2 b^{p-1}\,db
      +2\int_0^\infty\|A_{q-1}-F_b\|_2^2 b^{p-1}\,db\\
 &\le CL(u_q^2+u_{q-1}^2)\le CLu_q^2,
\end{align*}
because \(u_{q-1}=2u_q\). For \(q=0\), use \(U_0=A_0\)
and \(0\le A_0(i)\le1\) to obtain
\[
 \int_0^\infty\|U_0\|_2^2 b^{p-1}\,db
 \le\int_0^\infty|\supp A_0|b^{p-1}\,db\le CL.
\]
Since \(u_0=1/32\) is fixed, increasing the constant gives the
same bound \(CLu_0^2\) as for \(q\ge1\).
The output supports are disjoint, so
\(\sum_{W\in\mathcal U_{b,q}}\|W\|_2^2=\|U_q\|_2^2\).
Together, these estimates give
\begin{align}
 \int_0^\infty\sum_{W\in\mathcal U_{b,q}}
          [d(W)+\log(2L)]b^{p-1}\,db
     &\le CB_q\log(2L),\nonumber\\
 \int_0^\infty\sum_{W\in\mathcal U_{b,q}}
          |\supp W|b^{p-1}\,db&\le CL,\nonumber\\
 \int_0^\infty\sum_{W\in\mathcal U_{b,q}}
          \|W\|_2^2 b^{p-1}\,db&\le CLu_q^2
          \qquad(0\le q\le Q).
 \label{e:increment}
\end{align}
The integrands are measurable: the input subfamilies are measurable,
and the component construction uses only finite subfamilies of
fixed countable families.

Sum \eqref{e:lll} over \(W\in\mathcal U_{b,q}\). For its first
term, Cauchy--Schwarz, first over \(W\) and then over \(b\), gives
\begin{multline*}
 \int_0^\infty\sum_{W\in\mathcal U_{b,q}}
       \|W\|_2\sqrt{d(W)+\log(2L)}\,b^{p-1}\,db\\
 \le\left(\int_0^\infty\sum_{W\in\mathcal U_{b,q}}
                       \|W\|_2^2 b^{p-1}\,db\right)^{1/2}
     \left(\int_0^\infty\sum_{W\in\mathcal U_{b,q}}
              [d(W)+\log(2L)]b^{p-1}\,db\right)^{1/2}\\
 \le C(Lu_q^2)^{1/2}[B_q\log(2L)]^{1/2}.
\end{multline*}
For the second term, the same argument gives
\[
 L^{-1/2}\int_0^\infty\sum_{W\in\mathcal U_{b,q}}
       \|W\|_2\sqrt{|\supp W|}\,b^{p-1}\,db
 \le CL^{-1/2}(Lu_q^2)^{1/2}L^{1/2}=C\sqrt L\,u_q.
\]
Using \(U_q=\sum_{W\in\mathcal U_{b,q}}W\) and
\(B_q=u_q^{-p}\kappa_p\), we conclude that
\[
 \int_0^\infty\left|\sum_i\eta_iU_q(i)\right|b^{p-1}\,db
 \le C\sqrt{L\kappa_p\log(2L)}\,u_q^{1-p/2}
       +C\sqrt L\,u_q.
\]

\medskip\noindent\emph{Step 3. Recovering the moments by integration.}
First estimate the error at the last accuracy \(u_Q\).
Cauchy--Schwarz in the coordinates and then in \(b\), followed
by \eqref{e:approxe}, yields
\begin{align*}
 &\int_0^\infty\|F_b-A_Q\|_1 b^{p-1}\,db\\
 &\quad\le\int_0^\infty|\supp F_b\cup\supp A_Q|^{1/2}
                     \|F_b-A_Q\|_2 b^{p-1}\,db\\
 &\quad\le\left(\int_0^\infty|\supp F_b\cup\supp A_Q|
                                  b^{p-1}\,db\right)^{1/2}
       \left(\int_0^\infty\|F_b-A_Q\|_2^2
                                  b^{p-1}\,db\right)^{1/2}\\
 &\quad\le CLu_Q\le C\sqrt L.
\end{align*}

For \(t_i\ne0\), the substitution \(s=|t_i|/b\) and the
evenness of \(\psi\) give
\[
 \int_0^\infty F_b(i)b^{p-1}\,db=c_p|t_i|^p,
 \qquad c_p:=\int_1^3\psi(s)s^{-p-1}\,ds.
\]
Both sides vanish when \(t_i=0\). Since \(\psi(s)\ge1/2\)
on \([3/2,5/2]\) and \(0\le\psi\le1\),
\[
 \frac12(2/5)^3\le c_p\le\log3
 \qquad(p_0\le p\le2).
\]
In particular, dividing by \(c_p\) costs only an absolute
constant. The telescoping identity
\(F_b=\sum_{q=0}^QU_q+(F_b-A_Q)\) now gives
\begin{align*}
 c_p\left|\sum_i\eta_i|t_i|^p\right|
 &=\left|\int_0^\infty\sum_i\eta_iF_b(i)b^{p-1}\,db\right|\\
 &\le\sum_{q=0}^Q\int_0^\infty
          \left|\sum_i\eta_iU_q(i)\right|b^{p-1}\,db
       +\int_0^\infty\|F_b-A_Q\|_1 b^{p-1}\,db.
\end{align*}
All these integrals are finite by the preceding bounds.
Substitute the estimates from Step~2 and use
\(\sum_{q=0}^Qu_q\le2u_0\). After dividing by \(L\), we obtain
\begin{equation}\label{e:final}
 \frac1L\left|\sum_i\eta_i|t_i|^p\right|
 \le C\left[L^{-1/2}
       +\sqrt{\frac{\kappa_p\log(2L)}{L}}
                         \sum_{q=0}^{Q}u_q^{1-p/2}\right].
\end{equation}

\medskip\noindent\emph{Step 4. Uniform bounds in \(p\) and the conclusion.}
We estimate the last sum in two ranges. Since \(u_0<1\),
\[
 \sum_{q=0}^Qu_q^{1-p/2}
 \le\sum_{q=0}^\infty2^{-q/4}
 =\frac1{1-2^{-1/4}}
 \qquad(p\le3/2).
\]
For \(3/2<p<2\), simply use
\[
 \sum_{q=0}^Qu_q^{1-p/2}\le Q+1\le C\log(2L),
 \qquad
 \kappa_p\le\int_1^\infty s^{-3/2}\,ds=2.
\]
Consequently, \eqref{e:final} gives the uniform bound
\[
 \frac1L\left|\sum_i\eta_i|t_i|^p\right|
 \le CL^{-1/2}[\log(2L)]^{3/2}
 \qquad(3/2<p<2).
\]

If \(p_0=1\), then for \(1\le p\le3/2\),
\(\kappa_p\le\kappa_1=\log L\). The bounded geometric sum
in this range and \eqref{e:final} give
\(CL^{-1/2}\log(2L)\). Together with the preceding estimate,
this is bounded by \(C\rho_1(L)\) for all \(1\le p<2\).

If \(0<p_0<1\), the integral defining \(\kappa_p\) decreases
as \(p\) increases. Thus, for \(p_0\le p\le3/2\),
\[
 \kappa_p\le\kappa_{p_0}
 =\frac{L^{1-p_0}-1}{1-p_0}
 \le\frac{L^{1-p_0}}{1-p_0}.
\]
Using the bounded geometric sum in \eqref{e:final}, we obtain
\(CL^{-p_0/2}\sqrt{\log(2L)}=C\rho_{p_0}(L)\).
For \(3/2<p<2\), the earlier bound is also at most
\(C\rho_{p_0}(L)\), because
\[
 \frac{L^{-1/2}[\log(2L)]^{3/2}}
      {L^{-p_0/2}\sqrt{\log(2L)}}
 =L^{-(1-p_0)/2}\log(2L)
 \le C_{p_0}\qquad(L\ge2).
\]
We have therefore proved, for the same signs and every normalized
\((p,x)\),
\[
 \left|\sum_i\eta_i|t_i|^p\right|
 \le C\rho_{p_0}(L)L,
 \qquad p_0\le p<2.
\]

For \(2\le L<u_0^{-2}\), any paired signing satisfies
\(\left|\sum_i\eta_i|t_i|^p\right|\le\sum_i|t_i|^p\).
The function \(\rho_{p_0}\) has a positive minimum on
\([2,u_0^{-2}]\), so the same normalized estimate holds after
increasing a constant depending only on \(p_0\).

It remains to remove the normalization. For \(x\ne0\), set
\(T=\sum_i|\langle v_i,x\rangle|^p\). The frame identity
implies \(T>0\). Apply the normalized estimate to
\((L/T)^{1/p}x\) and multiply the result by \(T/L\). This gives
\[
 \left|\sum_i\eta_i|\langle v_i,x\rangle|^p\right|
 \le C\rho_{p_0}(L)\sum_i|\langle v_i,x\rangle|^p
 \qquad(p_0\le p<2).
\]
For \(x=0\), the inequality is immediate. Finally, put
\(J=\{i:\eta_i=1\}\). The signs are opposite on each pair,
so \(J\) contains exactly one index from each pair, and
\[
 \sum_{i\in J}|\langle v_i,x\rangle|^p
 -\frac12\sum_i|\langle v_i,x\rangle|^p
 =\frac12\sum_i\eta_i|\langle v_i,x\rangle|^p.
\]
This proves \eqref{eq:below-sign} for \(p_0\le p<2\).
The set \(J\) is independent of \(p\) and \(x\). For each fixed
\(x\), both finite moment sums are continuous in \(p\), so letting
\(p\uparrow2\) proves the endpoint as well.
\end{proof}

\paragraph{The single exponent \(p=2\).}
For completeness, the sharper factor \(L^{-1/2}\) at \(p=2\) follows from
\cite[Theorem~1.4]{MSS} with the prescribed pairs retained. Write the
pairs as \(\{i_j,i'_j\}\). Independently for each pair choose either
ordering \((a_j,b_j)=(v_{i_j},v_{i'_j})\) or
\((v_{i'_j},v_{i_j})\), each with probability \(1/2\), and an independent
uniform sign \(\sigma_j\). In \(\R^{2N}\), put
\[
 w_j=\sqrt{\frac2L}\,(a_j,\sigma_jb_j).
\]
The cross blocks of the expected covariance vanish, and
\[
 \sum_j\E w_jw_j^{\mathsf T}=I_{2N},\qquad
 \E\|w_j\|_2^2
 =\frac2L(\|v_{i_j}\|_2^2+\|v_{i'_j}\|_2^2)\le\frac4L.
\]
The cited theorem supplies a realization for which
\(\|\sum_jw_jw_j^{\mathsf T}\|_{\op}\le(1+2/\sqrt L)^2\).
Let \(J\) consist of the index used in the first block from each pair,
and write \(S_J=\sum_{i\in J}v_iv_i^{\mathsf T}\). Compressing to the
two diagonal blocks gives
\[
 \frac2L S_J\preceq(1+2/\sqrt L)^2I_N,\qquad
 \frac2L(LI_N-S_J)\preceq(1+2/\sqrt L)^2I_N.
\]
Consequently,
\[
 \|2S_J-LI_N\|_{\op}\le4\sqrt L+4,
\]
and hence, for every \(x\in\R^N\),
\[
 \left|\sum_{i\in J}|\langle v_i,x\rangle|^2
       -\frac12\sum_i|\langle v_i,x\rangle|^2\right|
 \le(2\sqrt L+2)\|x\|_2^2
 \le C L^{-1/2}\sum_i|\langle v_i,x\rangle|^2.
\]
This proves the sharper estimate for the single exponent \(p=2\).
For \(p_0\in(0,1]\), the preceding proof already supplies one selector
for the entire closed interval \([p_0,2]\).

%
%
\section*{Use of AI Tools}

The authors acknowledge the use of ChatGPT~6.2~Astra to develop the main mathematical argument and of ChatGPT~6.2~Sol for language and stylistic editing of the manuscript. All AI-generated material used was reviewed and revised by the authors. The authors take full responsibility for the content of the paper.

\end{document}